\documentclass[12pt]{amsart}
\usepackage{amsmath}
\usepackage{amssymb}
\usepackage{amsfonts}
\usepackage{amsthm}
\usepackage{enumerate}
\usepackage{tikz}
\usepackage{pb-diagram}
\usepackage{float}
\usepackage{hyperref}
\usepackage{graphicx}
\usetikzlibrary{matrix}

\theoremstyle{plain}
\newtheorem{theorem}{Theorem}[section]
\newtheorem{mainthm}{Theorem}
\newtheorem{lemma}[theorem]{Lemma}
\newtheorem{proposition}[theorem]{Proposition}

\theoremstyle{definition}

\newtheorem{definition}[theorem]{Definition}
\newtheorem{remark}[theorem]{Remark}
\newcommand{\N}{\mathbb N}
\newcommand{\Z}{\mathbb Z}
\newcommand{\Q}{\mathbb Q}
\newcommand{\R}{\mathbb R}
\newcommand{\C}{\mathbb C}
\newcommand{\T}{\mathbb T}
\makeatletter
\newcommand{\midhat}[2][0.75]{\mathpalette{\midhat@{#1}}{#2}}
\newcommand{\midhat@}[3]{%
  \ooalign{$\m@th#2#3$\cr
    \hidewidth\kern0.15em\scalebox{#1}[1]{$\m@th#2\widehat{\phantom{#3}}$}\hidewidth\cr}}
\renewcommand{\paragraph}{\@startsection{paragraph}{4}{\z@}%
  {1.5ex plus .5ex minus .2ex}{-0.6em}{\normalfont\bfseries}}
\makeatother
\begin{document}
\title{An Indecomposable Bohr Almost Periodic Multiset}
\author{Wayne M. Lawton}
\thanks{This work is supported by the Krasnoyarsk Mathematical Center and financed by the
Ministry of Science and Higher Education of the Russian Federation (Agreement No. 075-02-2026-1314).}
\begin{abstract}
In a previous paper (J. Geom. Anal. 32 (2022), Paper No. 60) the author
proved that every uniformly discrete Bohr almost periodic (BAP) set
$\Lambda \subset \mathbb{R}^n$ of toral type $m \geq n$ equals $\psi^{-1}(\Sigma)$,
where $\psi : \mathbb{R}^n \to (\mathbb{R}/\mathbb{Z})^m$ is a continuous homomorphism with a
dense image and $\Sigma$ is a finite disjoint union of
submanifolds $M$, each homeomorphic to $(\mathbb{R}/\mathbb{Z})^{m-n}$. Moreover, each
$\psi^{-1}(M)$ is a BAP perturbation of a rank-$n$ lattice subgroup of $\mathbb{R}^n$.
Lior Alon and Mario Kummer (arXiv:2611.24286) proved that uniformly
discrete crystalline measures with unit weights have this form,
where $\Sigma$ is the intersection of $(\mathbb{R}/\mathbb{Z})^m$ with a Lee--Yang variety.
We call a BAP multiset decomposable if it equals a finite sum of uniformly
discrete BAP sets. Examples include BAP perturbations of rank-$n$ lattice subgroups.
This paper constructs a BAP multiset $\psi^{-1}(\Sigma)$ in $\mathbb{R}^2$, where
$\Sigma \subset (\mathbb{R}/\mathbb{Z})^4$ is a genus-$2$ surface whose projection onto the
first two coordinates is a degree-$2$ Lipschitz map with two ramification points,
each assigned multiplicity $2$. We use a monodromy argument to
prove that this multiset is indecomposable, and we compute and illustrate its spectral
properties.
\end{abstract}
\maketitle

\tableofcontents
\section{Preliminaries}\label{Section 1}
\subsection{Motivation}\label{subsec:motivation}
We call a function
$\alpha : \R^n \to \{0\} \cup \N$ a multiset if
$\Lambda_\alpha := \alpha^{-1}(\N)$ is infinite and locally finite, and a
Bohr almost periodic (BAP) multiset if, in addition,
$\mu_\alpha := \sum_{\lambda \in \Lambda_\alpha} \alpha(\lambda)\, \delta_\lambda$ is a BAP
measure. We say that $\alpha$ is of toral type
$m \geq n$ if its spectrum generates a subgroup of $\R^n$ isomorphic to
$\Z^m$. We call a BAP multiset decomposable if it is a finite sum of uniformly
discrete BAP sets, and indecomposable otherwise. Uniformly discrete BAP
sets of toral type are studied in \cite{lawton1} and \cite{alon}.

The class of BAP multisets includes the BAP perturbations of
rank-$n$ lattice subgroups $L \subset \R^n$, defined by
\begin{equation}\label{perturb}
	\alpha(x) := |\{\ell \in L : \ell + \varphi(\ell) = x\}|, \quad x \in \R^n,
\end{equation}
where $\varphi : L \to \R^n$ is a BAP function. The following argument, based on
Bochner's condition (Lemma~\ref{BAPlem}(2)), shows that they are BAP multisets
and that they are decomposable.

Since $\varphi$ is BAP, it is bounded. Let $C := \sup_{\ell \in L}|\varphi(\ell)|$ and
$\delta := \min\{|\ell| : \ell \in L,\ \ell \neq 0\} > 0$, and choose $k \in \N$ with
$k\delta \geq 2C+1$. The lattice $L$ is the disjoint union of the $k^n$ cosets
$\kappa \in L/kL$, so $\alpha = \sum_{\kappa} \alpha_\kappa$, where
$\alpha_\kappa(x) := |\{\ell \in \kappa : \ell + \varphi(\ell) = x\}|$.

\emph{Each $\alpha_\kappa$ is uniformly discrete.} If $\ell, \ell'$ are distinct elements of
$\kappa$, then $\ell - \ell' \in kL\setminus\{0\}$, so $|\ell-\ell'| \geq k\delta$ and
\[
 \bigl|(\ell+\varphi(\ell)) - (\ell'+\varphi(\ell'))\bigr| \geq k\delta - 2C \geq 1 .
\]

\emph{Each $\alpha_\kappa$ is BAP.} Let $(u_i)$ be a sequence in $\R^n$. Write
$u_i = \tau_i + r_i$ with $\tau_i \in kL$ and $r_i$ in a bounded fundamental domain of
$kL$. Since $\varphi$ is BAP, after passing to a subsequence $(r_i)$ converges and the
functions $\varphi(\cdot - \tau_i)$ converge uniformly on $L$. Since
$\kappa + \tau_i = \kappa$, the translate of $\alpha_\kappa$ by $u_i$ consists of the points
$\ell + \varphi(\ell - \tau_i) + r_i$, $\ell \in \kappa$. Matching the points with the same
$\ell$ gives, for the metric $d_H$ defined in \eqref{dHeqn},
\[
 d_H(u_i\alpha_\kappa, u_j\alpha_\kappa) \leq
 \sup_{\ell \in L}|\varphi(\ell-\tau_i) - \varphi(\ell-\tau_j)| + |r_i - r_j| ,
\]
so $(u_i\alpha_\kappa)$ is a Cauchy sequence, and it converges by Lemma~\ref{dHlem1}.
Hence $\alpha_\kappa$ is BAP. The same argument with $k=1$ shows that $\alpha$ is BAP.
\hfill$\square$

In Section~\ref{Section 4} we construct an indecomposable BAP multiset. It follows
that not every BAP multiset is a BAP perturbation of a rank-$n$ lattice subgroup, or even a
finite sum of such perturbations. In Section~\ref{Section 5} we compute the Fourier
transform of this multiset and show that the multiset is not crystalline.

\subsection{Notation}
We write $:=$ for ``is defined to be'' and ``iff'' for ``if and only if''.
$|X|$ denotes the cardinality of a set $X$.
$\mathbb N := \{1,2,\dots\}$, and $\mathbb Z$, $\mathbb Q$, $\mathbb R$, $\mathbb C$
are the sets of integers, rationals, reals, and complex numbers.
$\cong$ denotes isomorphism of topological groups.
$\T := \R/\Z,$ resp. $\T_c := \{z \in \C : |z| = 1\},$
are topological groups under addition, resp. multiplication, and $\T \cong \T_c$ since
$x + \Z \mapsto e^{2\pi i x}$ is a continuous isomorphism from
$\T$ onto $\T_c.$
For any topological space $X,$ $C(X)$ is the
complex vector space of continuous $f : X \to \C,$
and $C_c(X)$ is its subspace of
functions whose support is a compact subset of $X.$
Throughout this paper $n\in\mathbb N$ and $E$ is an $n$-dimensional Euclidean
vector space with origin $0$ and norm $|u| := \sqrt{u\cdot u}.$
$B(u,R) := \{v\in E: |u-v|<R\}$ is the open ball with center $u\in E$ and radius $R>0.$

$[0,\infty]$ denotes the set of extended nonnegative real numbers.
For every sequence $a : \N \to E,$
$|a|_\infty := \sup_{n \in \N} |a(n)| \in [0,\infty].$
A nonempty set $\Lambda\subset E$ is called
\emph{locally finite} if $|\Lambda\cap B(0,R)|<\infty$ for every $R>0$;
\emph{uniformly discrete} if there exists $R_1>0$ such that the balls
$B(\lambda,R_1)$, $\lambda\in\Lambda$, are pairwise disjoint;
and \emph{relatively dense} if there exists $R_2>0$ such that the balls
$B(\lambda,R_2)$, $\lambda\in\Lambda$, cover $E$.
$\Lambda$ is called \emph{Delone} if it is both uniformly discrete and
relatively dense.
\subsection{Bohr Almost Periodic Functions}

We assume familiarity with the theory of uniformly or Bohr almost periodic (BAP) functions on locally compact groups, in particular on locally compact abelian groups, as expounded in \cite{corduneanu} and references therein.
We state the following equivalent definitions without proof.
Let $A$ be a locally compact abelian topological group.
$f \in C(A)$ is a
uniformly or Bohr almost
periodic (BAP) function if either of the following
equivalent conditions is satisfied:
\begin{enumerate}
\item For every $\epsilon > 0$ the set of
$\epsilon$-almost periods
\begin{equation}\label{AP1}
  P(f,\epsilon) := \{a \in A: \|f\,(\cdot-a)-f\|_\infty<\epsilon\}
\end{equation}
is a relatively dense subset of $A,$
i.e.\ there exists a compact set $K(f,\epsilon)\subset A$
such that
\begin{equation}\label{RD1}
  P(f,\epsilon)+K(f,\epsilon) = A.
\end{equation}
\item There exists a unique (up to $\cong$) compact topological group $G_f,$ a
continuous homomorphism
$h : A \to G_f$ with a dense image,
and an $F \in C(G_f)$ such that
$f = F \circ h$ and $G_f$ satisfies the following condition:
If $G_1$ is a compact topological group,
$h_1 : A \to G_1$ is a
continuous homomorphism with a dense image,
and $F_1 \in C(G_1)$ such that
$f = F_1\circ h_1,$
then there exists a continuous epimorphism
$\rho : G_1 \to G_f$ such that
$h = \rho \circ h_1$ and $F_1 = F \circ \rho.$
Moreover the function
$d_F : G_f \times G_f \to [0,\infty)$ defined by
\begin{equation}\label{RD}
  d_F(x,y) =
\|F(\cdot - x) - F(\cdot  - y)\|_\infty
\end{equation}
is a metric on $G_f,$ hence
$G_f$ is metrizable.
We call $G_f$ the compactification of
$f.$
\end{enumerate}

\subsection{BAP Measures and Distributions}

$C_c(E)$ is equipped with the inductive limit topology: the
finest locally convex topology that makes every
inclusion $C_c(B(0,R)) \subset C_c(E)$ continuous. Its linear dual
$C_c^{\prime}(E)$ is the space of
Radon measures.
$\mu \in C_c^\prime(E)$
is called a BAP measure if
$f * \mu$  is a BAP function for every $f \in C_c(E).$

$\mathcal S(E)$ is the space of Schwartz functions on $E.$
Its linear dual $\mathcal S^\prime (E)$ is the space of tempered distributions on $E.$
$\mu \in \mathcal S^\prime(E)$
is called a BAP tempered
distribution if $f * \mu$ is a
BAP function for every
$f \in \mathcal S(E).$

\begin{remark}
In 2000, Lagarias, in a landmark survey paper
(\cite{lagarias}, p. 15, Definition 3.5)
called a Delone subset
$\Lambda \subset \R^n$
Bohr almost periodic if the associated Radon measure $\mu_\Lambda := \sum_{\lambda \in \Lambda}
\delta_\lambda,$ where $\delta_\lambda$ is point measure at $\lambda,$ is a uniformly almost periodic distribution.
\end{remark}

\begin{lemma}
If $\mu$ is a positive Radon measure, then $\mu$ is a BAP measure iff it is a BAP tempered distribution.
\end{lemma}
\begin{proof}
This follows from (\cite{lawton2}, Proposition 1).
\end{proof}

\section{Multisets}\label{Section 2}

\begin{definition}\label{multiset}
A multiset in $E$ is a function
$\alpha : E\to \{0\} \cup \N$ such that
$\Lambda_\alpha := \alpha^{-1}(\mathbb N)$
is infinite and locally finite.
It is called uniformly discrete
if $\alpha : E \to \{0,1\}$
and $\Lambda_\alpha$ is uniformly discrete.
Let $\mathcal M(E)$ denote the set of
multisets in $E,$
$\mathcal M_{ud}(E)$ its subset of
uniformly discrete multisets, and $\mathcal D(E)$ the set of
$\alpha\in\mathcal M_{ud}(E)$ such that $\Lambda_\alpha$ is Delone.
\end{definition}
For $E = \R$ define
$\alpha_1, \alpha_2 : E \to \{0, 1\}$
with
$\Lambda_{\alpha_1} = \Z$
and
$\Lambda_{\alpha_2} = \sqrt 2 \Z + 1/2.$
Then
$\alpha := \alpha_1 + \alpha_2 : E \to \{0,1\}$
and
$\Lambda_\alpha = \Z \cup (\sqrt 2 \Z + 1/2).$
$\alpha_1, \alpha_2 \in \mathcal D(E)$
but $\alpha \notin \mathcal D(E)$ since
$0$ is a limit point of
$\Lambda_\alpha - \Lambda_\alpha$
so $\Lambda_\alpha$ is not a Delone subset of
$E.$ If $\beta_1, \beta_2 : E \to \{0,1\}$
with $\Lambda_{\beta_1} = 2\Z$ and
$\Lambda_{\beta_2} = 3\Z,$
then $\beta = \beta_1 + \beta_2$ satisfies
$\Lambda_\beta = 2\Z \cup 3\Z$ which is a Delone
subset of $E$ but $\beta \notin \mathcal D(E)$ since
$\beta(6\Z) = \{2\}.$

Clearly for every multiset $\alpha,$
$\Lambda_\alpha$ is countably infinite
and $\alpha : \Lambda_\alpha \to \N.$
Therefore $\alpha$ can be
represented by a sequence
$a : \N \to E$
satisfying
\begin{equation}\label{enum}
  \alpha(\lambda) =|a^{-1}(\lambda)|,
\ \ \lambda \in \Lambda_\alpha.
\end{equation}
Moreover, sequences $a$ and $a^\prime$
represent the same multiset iff
there exists a bijection
$\sigma : \N \to \N$ such that
$a^\prime = a \circ \sigma.$
Define
$d_H : \mathcal M(E) \times \mathcal M(E) \to [0,\infty]$
by
\begin{equation}\label{dHeqn}
	d_H(\alpha,\beta) :=
\inf_\sigma |b - a\circ \sigma|_\infty,
\end{equation}
where $\alpha,$ resp. $\beta$ are represented by
sequences $a,$ resp. $b,$
and $\sigma$ ranges over all bijections of $\N.$
The following result was
proved by Kolbasina \cite{kolbasina}
for $(\mathcal M(E),d_H)$ in a Russian
language paper. For completeness we provide
a proof.

For $r>0$ let $\mathcal M_{ud}(E,r)$ denote the set of $\alpha\in\mathcal M(E)$
such that $\alpha(E)\subset\{0,1\}$ and $|\lambda-\lambda'|\ge r$ for all
distinct $\lambda,\lambda'\in\Lambda_\alpha$. Since the balls
$B(\lambda,R_1)$, $\lambda\in\Lambda_\alpha$, are pairwise disjoint iff
$|\lambda-\lambda'|\ge 2R_1$ for all distinct $\lambda,\lambda'\in\Lambda_\alpha$,
\begin{equation}\label{udunion}
 \mathcal M_{ud}(E)=\bigcup_{r>0}\mathcal M_{ud}(E,r)
 =\bigcup_{k\in\N}\mathcal M_{ud}(E,1/k).
\end{equation}

\begin{lemma}\label{dHlem1}
$(\mathcal M(E), d_H)$ is a complete metric space.
For every $r > 0,$
$\mathcal M_{ud}(E,r)$ is a closed subset.
\end{lemma}

\begin{remark}
Here a metric is allowed to take the value $\infty$ (an extended metric):
for $\alpha:=\mathbf 1_{\Z}$ and $\beta:=\mathbf 1_{2\Z}$ in $E=\R$ we have
$d_H(\alpha,\beta)=\infty$, since a bijection $\Z\to 2\Z$ moving every point
by at most $C$ would map the $2R+1$ points of $\Z\cap[-R,R]$ injectively into
the at most $R+C+1$ points of $2\Z\cap[-R-C,R+C]$, which is impossible for
large $R$. Completeness means that every Cauchy sequence converges.
Part (2) of the proof shows that $d_H/(1+d_H)$ is a finite metric with the same
topology and the same Cauchy sequences, so nothing is lost by this convention.
\end{remark}

\begin{proof}
Throughout, an \emph{enumeration} of $\alpha\in\mathcal M(E)$ is a sequence
$a:\N\to E$ with $a(\N)=\Lambda_\alpha$ that satisfies \eqref{enum}, and
$\sigma,\tau,\pi$ denote bijections of $\N$. Every fibre $a^{-1}(\lambda)$,
$\lambda\in\Lambda_\alpha$, is finite, and $\Lambda_\alpha\cap B$ is finite
for every bounded $B\subset E$. Since
$a^{-1}(B)=\bigcup_{\lambda\in\Lambda_\alpha\cap B}a^{-1}(\lambda)$,
\begin{equation}\label{bddfinite}
 a^{-1}(B)\ \text{is finite for every bounded } B\subset E .
\end{equation}

\medskip\noindent\textbf{(1) $d_H$ is a well-defined extended metric.}

\emph{Independence of the enumerations.}
Let $a'=a\circ\sigma'$ and $b'=b\circ\tau'$ be other enumerations of $\alpha$
and $\beta$. Substituting $m=\tau'(k)$,
\[
 \sup_k|b'(k)-a'(\sigma(k))|
 =\sup_m\bigl|b(m)-a\bigl(\sigma'\sigma\tau'^{-1}(m)\bigr)\bigr| ,
\]
and $\sigma\mapsto\sigma'\sigma\tau'^{-1}$ is a bijection of the set of all
bijections of $\N$. Hence the infimum in \eqref{dHeqn} does not depend on the
choice of $a$ and $b$.

\emph{Symmetry and $d_H(\alpha,\alpha)=0$.}
Substituting $i=\sigma(k)$ gives
$\sup_k|b(k)-a(\sigma(k))|=\sup_i|a(i)-b(\sigma^{-1}(i))|$, and $\sigma^{-1}$
ranges over all bijections as $\sigma$ does, so
$d_H(\alpha,\beta)=d_H(\beta,\alpha)$. Taking $b=a$ and $\sigma=\mathrm{id}$
gives $d_H(\alpha,\alpha)=0$.

\emph{Triangle inequality.}
Let $a,b,c$ enumerate $\alpha,\beta,\gamma$ and let $\sigma,\tau$ be
bijections. For every $k$,
\[
 |c(k)-a(\sigma\tau(k))|\le|c(k)-b(\tau(k))|+|b(\tau(k))-a(\sigma(\tau(k)))|
 \le |c-b\circ\tau|_\infty+|b-a\circ\sigma|_\infty ,
\]
because the last term is a supremum over all indices, including $\tau(k)$.
Since $\sigma\tau$ is a bijection,
$d_H(\alpha,\gamma)\le|b-a\circ\sigma|_\infty+|c-b\circ\tau|_\infty$.
Taking the infimum over $\sigma$ and then over $\tau$ gives
$d_H(\alpha,\gamma)\le d_H(\alpha,\beta)+d_H(\beta,\gamma)$, with the usual
convention $s+\infty=\infty$.

\emph{Positivity.}
Let $d_H(\alpha,\beta)=0$ and fix $x\in E$. We show $\alpha(x)\ge\beta(x)$;
the reverse inequality follows by symmetry, and so $\alpha=\beta$.
Let $p:=\beta(x)$; if $p=0$ there is nothing to prove. Let
$k_1,\dots,k_p$ be the distinct indices with $b(k_i)=x$. The set
$F:=\Lambda_\alpha\cap B(x,1)$ is finite, so
\[
 r:=\min\bigl(\{1\}\cup\{|u-x|:u\in F,\ u\ne x\}\bigr)>0 .
\]
Since $d_H(\alpha,\beta)=0<r$ there is a bijection $\sigma$ with
$|b-a\circ\sigma|_\infty<r$. Then $y_i:=a(\sigma(k_i))\in\Lambda_\alpha$ and
$|y_i-x|<r\le1$, so $y_i\in F$, and by the choice of $r$, $y_i=x$.
Since $\sigma$ is injective, $\sigma(k_1),\dots,\sigma(k_p)$ are $p$ distinct
elements of $a^{-1}(x)$. Therefore $\alpha(x)=|a^{-1}(x)|\ge p=\beta(x)$.

\medskip\noindent\textbf{(2) A finite metric with the same topology and
Cauchy sequences.}
Let $\phi(t):=t/(1+t)$ for $t\in[0,\infty)$ and $\phi(\infty):=1$. Then
$\phi$ is increasing, $\phi(t)=0$ iff $t=0$, and for $s,t<\infty$
\[
 \phi(s+t)=\frac{s}{1+s+t}+\frac{t}{1+s+t}\le\phi(s)+\phi(t),
\]
while the case $s=\infty$ or $t=\infty$ is trivial. Hence
$\rho:=\phi\circ d_H$ is a metric with $\rho\le1$. For $0<\varepsilon<1$,
\[
 \rho(\alpha,\beta)<\varepsilon\iff
 d_H(\alpha,\beta)<\tfrac{\varepsilon}{1-\varepsilon},
 \qquad
 d_H(\alpha,\beta)<\varepsilon\Longrightarrow\rho(\alpha,\beta)<\varepsilon .
\]
So every $\rho$-ball of radius $\varepsilon<1$ is a $d_H$-ball, and every
$d_H$-ball of radius $\varepsilon<1$ lies in the $\rho$-ball of radius
$\varepsilon$ with the same center. Thus $\rho$ and $d_H$ induce the same
topology, and a sequence is Cauchy (resp.\ convergent) for $\rho$ iff it is
Cauchy (resp.\ convergent) for $d_H$. In particular completeness of $d_H$,
proved next, is equivalent to completeness of $\rho$.

\medskip\noindent\textbf{(3) Completeness.}
Let $(\alpha_j)_{j\in\N}$ be a Cauchy sequence in $\mathcal M(E)$. Choose
indices $j_1<j_2<\cdots$ such that $d_H(\alpha_j,\alpha_k)<2^{-l}$ whenever
$j,k\ge j_l$. If the subsequence $(\alpha_{j_l})_l$ converges to $\alpha$, then
$d_H(\alpha_k,\alpha)\le d_H(\alpha_k,\alpha_{j_l})+d_H(\alpha_{j_l},\alpha)$
shows that $\alpha_k\to\alpha$. Relabelling, we may therefore assume
\[
 d_H(\alpha_j,\alpha_{j+1})<2^{-j}\qquad(j\in\N).
\]

\emph{Aligned enumerations.}
Let $a_1$ enumerate $\alpha_1$. Given an enumeration $a_j$ of $\alpha_j$, let
$b$ enumerate $\alpha_{j+1}$ and, by the definition of $d_H$, choose a
bijection $\pi$ with $|b-a_j\circ\pi|_\infty<2^{-j}$. Then
$a_{j+1}:=b\circ\pi^{-1}$ is an enumeration of $\alpha_{j+1}$, and
substituting $k=\pi^{-1}(i)$ gives
\[
 |a_{j+1}(i)-a_j(i)|<2^{-j}\qquad(i\in\N).
\]
Hence for $k>j$ and every $i$,
$|a_k(i)-a_j(i)|<\sum_{l=j}^{k-1}2^{-l}<2^{-j+1}$. So each sequence
$(a_j(i))_j$ is Cauchy in $E$ and converges to some $a(i)\in E$, and letting
$k\to\infty$,
\begin{equation}\label{unif}
 |a_j(i)-a(i)|\le 2^{-j+1}\qquad(i,j\in\N).
\end{equation}

\emph{The limit is a multiset.}
Let $B\subset E$ be bounded and choose $R>0$ with $B\subset B(0,R)$. By
\eqref{unif} with $j=2$, $a(i)\in B$ implies $|a_2(i)|<R+\tfrac12$, so
$a^{-1}(B)\subset a_2^{-1}\bigl(B(0,R+\tfrac12)\bigr)$, which is finite by
\eqref{bddfinite}. Thus
\begin{equation}\label{afinite}
 a^{-1}(B)\ \text{is finite for every bounded } B\subset E .
\end{equation}
Define $\alpha:E\to\{0\}\cup\N\cup\{\infty\}$ by $\alpha(u):=|a^{-1}(u)|$.
By \eqref{afinite} with $B=\{u\}$, $\alpha(u)<\infty$, so
$\alpha:E\to\{0\}\cup\N$, and $\Lambda_\alpha=a(\N)$.
For bounded $B$, $\Lambda_\alpha\cap B=a\bigl(a^{-1}(B)\bigr)$ is finite by
\eqref{afinite}, so $\Lambda_\alpha$ is locally finite.
If $\Lambda_\alpha$ were finite it would be bounded, and \eqref{afinite} with
$B=\Lambda_\alpha$ would make $\N=a^{-1}(\Lambda_\alpha)$ finite; hence
$\Lambda_\alpha$ is infinite. Therefore $\alpha\in\mathcal M(E)$, and $a$ is
an enumeration of $\alpha$.

\emph{Convergence.}
Using the enumerations $a_j$ and $a$ and $\sigma=\mathrm{id}$ in
\eqref{dHeqn}, together with \eqref{unif},
\[
 d_H(\alpha_j,\alpha)\le|a-a_j|_\infty\le 2^{-j+1}\longrightarrow0 .
\]
Hence every Cauchy sequence in $(\mathcal M(E),d_H)$ converges, and
$(\mathcal M(E),d_H)$ is complete.

\medskip\noindent\textbf{(4) $\mathcal M_{ud}(E,r)$ is closed.}
By (2) the topology of $d_H$ is given by the metric $\rho$, so it suffices to
show that $\mathcal M_{ud}(E,r)$ is sequentially closed. Fix $r>0$, let
$\alpha_j\in\mathcal M_{ud}(E,r)$ and $\alpha\in\mathcal M(E)$ satisfy
$d_H(\alpha_j,\alpha)\to0$, let $a$ enumerate $\alpha$, and let $a_j$
enumerate $\alpha_j$.

Since $\alpha_j$ takes values in $\{0,1\}$, \eqref{enum} gives
$|a_j^{-1}(\lambda)|=1$ for every $\lambda\in\Lambda_{\alpha_j}$, so $a_j$ is
injective. Hence for distinct indices $p\ne q$ the points $a_j(p)$ and
$a_j(q)$ are distinct points of $\Lambda_{\alpha_j}$, and
\begin{equation}\label{sepj}
 |a_j(p)-a_j(q)|\ge r\qquad(p\ne q).
\end{equation}

Fix distinct $i,k\in\N$ and $\varepsilon>0$. Choose $j$ with
$d_H(\alpha_j,\alpha)<\varepsilon$ and, by \eqref{dHeqn}, a bijection $\sigma$
of $\N$ with $|a-a_j\circ\sigma|_\infty<\varepsilon$. Since
$\sigma(i)\ne\sigma(k)$, \eqref{sepj} and the triangle inequality give
\[
 |a(i)-a(k)|\ \ge\ |a_j(\sigma(i))-a_j(\sigma(k))|
 -|a(i)-a_j(\sigma(i))|-|a(k)-a_j(\sigma(k))|\ >\ r-2\varepsilon .
\]
Since $\varepsilon>0$ is arbitrary,
\begin{equation}\label{seplim}
 |a(i)-a(k)|\ge r\qquad(i\ne k).
\end{equation}
In particular $a$ is injective, so $\alpha(\lambda)=|a^{-1}(\lambda)|=1$ for
every $\lambda\in\Lambda_\alpha$, that is, $\alpha(E)\subset\{0,1\}$.
Moreover any two distinct points of $\Lambda_\alpha=a(\N)$ have the form
$a(i),a(k)$ with $i\ne k$, so by \eqref{seplim} they are at distance at
least $r$. Therefore $\alpha\in\mathcal M_{ud}(E,r)$, and
$\mathcal M_{ud}(E,r)$ is closed. By \eqref{udunion}, $\mathcal M_{ud}(E)$ is
a countable union of closed subsets.
\end{proof}

\begin{remark}
$\mathcal M_{ud}(E)$ itself is not closed, because the separation constant
can tend to $0$ along a convergent sequence. Fix an orthonormal basis
$e_1,\dots,e_n$ of $E$ and identify $\Z^n$ with
$\Z e_1+\cdots+\Z e_n$. For $j\ge2$:
\begin{enumerate}
\item Let $\alpha_j:=\mathbf 1_{\Z^n\cup(\Z^n+e_1/j)}$ and
$\alpha:=2\cdot\mathbf 1_{\Z^n}$. Then $\alpha_j\in\mathcal M_{ud}(E,1/j)$.
Enumerate $\alpha$ by listing each point of $\Z^n$ twice, and match the two
copies of $\ell$ with $\ell$ and $\ell+e_1/j$. This bijection moves every
point by at most $1/j$, so $d_H(\alpha_j,\alpha)\le1/j\to0$. But $\alpha$
takes the value $2$, so $\alpha\notin\mathcal M_{ud}(E)$.
\item The limit can fail to be uniformly discrete even when it takes values
in $\{0,1\}$. For $\ell\in\Z^n$ with $|\ell|\ge2$ put
$t_\ell:=1/|\ell|$ and $t_{\ell,j}:=\max(1/|\ell|,1/j)$, both in
$(0,\tfrac12]$, and let
\[
 A:=\Z^n\cup\{\ell+t_\ell e_1:|\ell|\ge2\},\qquad
 A_j:=\Z^n\cup\{\ell+t_{\ell,j}e_1:|\ell|\ge2\}.
\]
The point $\ell+te_1$ with $0<t\le\tfrac12$ lies at distance $t$ from $\ell$
and at distance at least $\tfrac12$ from every other point of $A$, resp.\ of $A_j$.
Hence $\mathbf 1_{A_j}\in\mathcal M_{ud}(E,1/j)$, while $\mathbf 1_A$ is a
multiset with values in $\{0,1\}$ that is not uniformly discrete, since
$|(\ell+t_\ell e_1)-\ell|=1/|\ell|\to0$. Matching $\ell$ with $\ell$ and
$\ell+t_{\ell,j}e_1$ with $\ell+t_\ell e_1$ moves every point by at most
$|t_{\ell,j}-t_\ell|\le1/j$, so $d_H(\mathbf 1_{A_j},\mathbf 1_A)\le1/j\to0$.
\end{enumerate}
\end{remark}

\begin{remark}
Let $\alpha,\beta\in\mathcal M(\R)$ take values in $\{0,1\}$ and put
$A:=\alpha^{-1}(1)$, $B:=\beta^{-1}(1)$.
Then $d_H(\alpha,\beta)\ge d_{\mathrm{Haus}}(A,B)$, where
\begin{equation}\label{Haus}
  d_{\mathrm{Haus}}(A,B):=\max\Bigl\{\sup_{a\in A}\inf_{b\in B}d(a,b),\
  \sup_{b\in B}\inf_{a\in A}d(a,b)\Bigr\}
\end{equation}
is the Hausdorff distance (see \cite[p.~280, Exercise~7]{munkres}, where it is
defined for nonempty closed bounded sets; here it may equal $\infty$).
Equality can fail: for $A=\{1,2,3,\dots\}$ and $B=A\cup\{1/2\}$ in $\mathbb R$ we
have $d_{\mathrm{Haus}}(A,B)=1/2$, but $d_H(\alpha,\beta)=1$, because a
bijection $B\to A$ with all displacements $<1$ must fix every integer and then
has no image left for $1/2$.
Thus $d_H$ is a ``bijective'' refinement of the Hausdorff distance.
\end{remark}
For a multiset $\alpha$ define its translation by $u \in E$
\begin{equation}\label{ualpha}
	(u\alpha)(v) := \alpha(v-u), \  \ v \in E,
\end{equation}
and
$d_\alpha : E \times E\to [0,\infty)$
by
\begin{equation}\label{dalpha}
	d_\alpha(u,v) := d_H(u\alpha,v\alpha), \ \ u, v \in E.
\end{equation}
Clearly $d_H$ and hence $d_\alpha$ are
translation invariant. Moreover
\begin{equation}\label{tran}
	d_\alpha(u,v) \leq |u-v|, \ \ u, v \in E,
\end{equation}
hence translation defines a continuous group action
of $E$ by isometries on $\mathcal M(E).$
Define the group of periods of a multiset $\alpha$ in $E$ by
\begin{equation}\label{perioid}
	P(\alpha) := \{u \in E: u\alpha = \alpha\}.
\end{equation}
\begin{lemma}\label{dalphalem}
$P(\alpha)$ satisfies the following properties:
\begin{enumerate}
\item $d_\alpha$ is a pseudometric on $E,$ and
a metric iff $P(\alpha) = \{0\}.$
\item $P(\alpha)$ is a closed subgroup of $E.$
\item $P(\alpha) \cong \Z^p$ where $0 \leq p \leq \dim E.$
\item If $p = \dim E$ then there exists a finite
$S \subset E$ such that
$\Lambda_\alpha = S + P(\alpha)$ and for every
$s \in S$ and $u \in P(\alpha),$
$\alpha(s + u) = \alpha(s).$
\end{enumerate}
\end{lemma}
\begin{proof}
(1) $d_\alpha$ satisfies nonnegativity, symmetry and the triangle inequality since $d_H$ is a metric, hence
it is a pseudometric.
$d_\alpha(u,v) = 0$ iff $d_H(u\alpha,v\alpha) = 0$
iff $d_H((u-v)\alpha,\alpha) = 0.$ Since
Lemma \ref{dHlem1} implies that $d_H$ is a metric
it follows that $d_\alpha(u,v) = 0$ iff
$u-v \in P(\alpha).$
\newline
(2) Clearly $P(\alpha)$ is a subgroup of $E.$
To show it is closed assume that a
sequence $u_j \in P(\alpha)$ converges to $u.$
It suffices to prove that $u \in P(\alpha).$
(\ref{tran}) implies that
$d_H(\alpha,u\alpha) = d_H(u_j\alpha,u\alpha) \leq |u_j-u|.$ Since
Lemma \ref{dHlem1} implies that $d_H$ is a metric, $u\alpha = \alpha$ and hence $u \in P(\alpha).$
\newline
(3) Since $P(\alpha)$ is a closed subgroup of $E,$
(\cite{bourbaki}, TG VII. 2. Sous-groupes fermés
de $\mathbb R^n$) implies that
$P(\alpha) \cong \Z^p \oplus \R^q $
where $p+q \leq \dim E.$
Since $\Lambda_\alpha$ is locally finite it is countable
hence $q = 0.$
\newline
(4) Write $P:=P(\alpha)$ and $n:=\dim E$, and assume $p=n$.
First, for $u\in E$, \eqref{ualpha} shows that $u\in P$ iff
$\alpha(v-u)=\alpha(v)$ for all $v\in E$, that is, iff
\begin{equation}\label{Pinv}
 \alpha(w+u)=\alpha(w)\qquad\text{for all } w\in E .
\end{equation}
In particular $\Lambda_\alpha+u=\Lambda_\alpha$ for every $u\in P$.

Since $P$ is a discrete subgroup of $E$ isomorphic to $\Z^n$, it has a
$\Z$-basis $v_1,\dots,v_n$ that is linearly independent over $\R$
(\cite{bourbaki}, TG VII.1, Th\'eor\`eme~1); thus $v_1,\dots,v_n$ is a basis
of $E$ and $P=\Z v_1+\cdots+\Z v_n$. Let
\[
 D:=\Bigl\{\textstyle\sum_{i=1}^n t_iv_i:\ 0\le t_i<1\Bigr\}.
\]
$D$ is bounded, and every $w\in E$ can be written uniquely as $w=d+u$ with
$d\in D$ and $u\in P$: if $w=\sum_i x_iv_i$, take
$u=\sum_i\lfloor x_i\rfloor v_i$. Put
\[
 S:=\Lambda_\alpha\cap D .
\]
$S$ is finite because $\Lambda_\alpha$ is locally finite and $D$ is bounded.

\emph{$\Lambda_\alpha=S+P$.}
If $s\in S$ and $u\in P$, then $s+u\in\Lambda_\alpha+u=\Lambda_\alpha$, so
$S+P\subset\Lambda_\alpha$. Conversely, let $\lambda\in\Lambda_\alpha$ and write
$\lambda=d+u$ with $d\in D$ and $u\in P$. Then
$d=\lambda-u\in\Lambda_\alpha-u=\Lambda_\alpha$, so $d\in S$ and
$\lambda\in S+P$.

\emph{$\alpha$ is constant on each coset.}
For $s\in S$ and $u\in P$, \eqref{Pinv} with $w=s$ gives
$\alpha(s+u)=\alpha(s)$.

\smallskip\noindent
\emph{Remark.} The converse fails without a further hypothesis:
for $\alpha:=\mathbf 1_{\Z\times\{0\}}$ in $E=\R^2$ we have
$\Lambda_\alpha=\{0\}+P(\alpha)$ with $P(\alpha)=\Z\times\{0\}$, so $p=1<2$.
It holds if $\Lambda_\alpha$ is relatively dense (in particular if $\alpha$ is
BAP): if $p<n$, then $P$ spans a proper subspace $V$, and $\Lambda_\alpha=S+P$
lies within distance $\max_{s\in S}|s|$ of $V$, so it misses balls of any
radius centred far from $V$ along a unit vector orthogonal to $V$.
\end{proof}

Every $\alpha \in \mathcal M(E)$ defines the Radon measure
\begin{equation}\label{mu}
\mu_\alpha :=
\sum_{u \in \Lambda_\alpha}
\alpha(u) \, \delta_u
\end{equation}
where $\delta_u$ is point measure at $u.$
If $f : E\to \mathbb C$ is continuous with compact support,
then the convolution
$f * \mu_\alpha : E\to \mathbb C,$
defined by
\begin{equation}\label{conv}
	(f * \mu_\alpha)(v) =
\sum_{u \in \Lambda_\alpha}
\alpha(u) f\,(v-u), \ \ v \in E,
\end{equation}
is continuous. The sums in (\ref{mu}) and (\ref{conv}) make
sense since the support of $\alpha$ is locally finite, hence
countable. $f * \mu_\alpha$ is continuous since the compact support of
$f$ implies that, for $v$ in any bounded set, only a finite number of
terms in (\ref{conv}) are nonzero.

\section{BAP Multisets}\label{Section 3}

For any multiset $\alpha$ and $\epsilon > 0$ define its set of $\epsilon$-almost periods

\begin{equation}\label{AP2}
	P(\alpha, \epsilon) :=
\{u \in E: d_H(u\alpha,\alpha) < \epsilon\}.
\end{equation}

Compare this with (\ref{AP1}).

\begin{definition}\label{BAPmultiset}
A multiset $\alpha$ is called Bohr almost periodic
(BAP) if for every $\epsilon > 0$ the set
$P(\alpha,\epsilon)$ is a relatively dense subset of the group
$E$ as defined by (\ref{RD1}).
Let $\mathcal B(E)$ denote the set of BAP multisets in
$E,$ and for $r > 0$ define
$\mathcal B_{ud}(E,r) :=
\mathcal B(E) \cap \mathcal M_{ud}(E,r).$
\end{definition}

\begin{lemma}\label{BAPlem}
$\mathcal B(E)$ and, for every $r>0,$
$\mathcal B_{ud}(E,r)$
are closed subsets of $(\mathcal M(E),d_H).$
The following conditions on
$\alpha \in \mathcal M(E)$
are equivalent:
\begin{enumerate}
% 1
\item $\alpha \in \mathcal  B(E).$
% 2
\item (Bochner's condition) Every sequence $u_n$ in $E$
has a subsequence
$v_j = u_{n_j}$ such
that $v_j\alpha$ converges.
% 3
\item $\mu_\alpha$ is a BAP measure.
% 4
\item $d_\alpha$ is a totally bounded pseudometric on $E.$
\end{enumerate}
\end{lemma}
\begin{proof}
That $\mathcal B(E)$ is closed is (\cite{favorov1}, Theorem~1 and the remark
following it);
$\mathcal B_{ud}(E,r)$ is then closed by
Lemma~\ref{dHlem1}.
$(1)\iff(2)$ is (\cite{favorov1}, Theorem~2), and
$(1)\iff(3)$ is (\cite{favorov1}, Theorem~11).

\medskip\noindent
\emph{Preliminaries.}
For $u,v\in E$ and $x\in E$, \eqref{ualpha} gives
$(u(v\alpha))(x)=(v\alpha)(x-u)=\alpha(x-u-v)=((u+v)\alpha)(x)$, so
$u(v\alpha)=(u+v)\alpha$. Moreover $d_H$ is translation invariant,
$d_H(w\beta,w\gamma)=d_H(\beta,\gamma)$ for $w\in E$ and
$\beta,\gamma\in\mathcal M(E)$, because if $b,c$ enumerate $\beta,\gamma$
then $b+w,c+w$ enumerate $w\beta,w\gamma$ and
$(b+w)-(c+w)\circ\sigma=b-c\circ\sigma$. Hence for all $u,v\in E$
\begin{equation}\label{dalphaP}
 d_\alpha(u,v)=d_H\bigl(v((u-v)\alpha),v\alpha\bigr)
 =d_H\bigl((u-v)\alpha,\alpha\bigr),
 \ \ \text{so}\ \
 d_\alpha(u,v)<\epsilon \iff u-v\in P(\alpha,\epsilon).
\end{equation}
By Lemma \ref{dalphalem}(1), $d_\alpha$ is a pseudometric on $E$. It is
\emph{totally bounded} if for every $\epsilon>0$ there exist
$u_1,\dots,u_N\in E$ such that every $w\in E$ satisfies
$d_\alpha(w,u_i)<\epsilon$ for some $i$.

\medskip\noindent
$(1)\Rightarrow(4).$
Let $\epsilon>0$. By (1) there is a compact $K\subset E$ with
$P(\alpha,\epsilon/2)+K=E$. Since $K$ is compact in the Euclidean metric,
there exist $k_1,\dots,k_N\in K$ such that every $k\in K$ satisfies
$|k-k_i|<\epsilon/2$ for some $i$. Let $w\in E$ and write $w=\tau+k$ with
$\tau\in P(\alpha,\epsilon/2)$ and $k\in K$; choose $i$ with
$|k-k_i|<\epsilon/2$. By \eqref{dalphaP} and \eqref{tran},
\[
 d_\alpha(w,k_i)\le d_\alpha(\tau+k,k)+d_\alpha(k,k_i)
 < \tfrac{\epsilon}{2}+|k-k_i|<\epsilon .
\]
Hence the $d_\alpha$-balls of radius $\epsilon$ centred at
$k_1,\dots,k_N$ cover $E$, and $d_\alpha$ is totally bounded.

\medskip\noindent
$(4)\Rightarrow(1).$
Let $\epsilon>0$ and choose $u_1,\dots,u_N\in E$ such that every $w\in E$
satisfies $d_\alpha(w,u_i)<\epsilon$ for some $i$. Put
$K(\alpha,\epsilon):=\{u_1,\dots,u_N\}$, which is finite and hence compact.
Given $w\in E$, choose such an $i$ and set $\tau:=w-u_i$. By
\eqref{dalphaP}, $\tau\in P(\alpha,\epsilon)$, and $w=\tau+u_i$. Therefore
$P(\alpha,\epsilon)+K(\alpha,\epsilon)=E$, so $P(\alpha,\epsilon)$ is
relatively dense for every $\epsilon>0$, that is,
$\alpha\in\mathcal B(E)$.

\medskip\noindent
$(2)\iff(4).$
By \eqref{dalpha}, a sequence $(u_k)$ in $E$ is Cauchy for $d_\alpha$ iff
$(u_k\alpha)$ is Cauchy in $(\mathcal M(E),d_H)$, and by
Lemma \ref{dHlem1} this holds iff $(u_k\alpha)$ converges. (A convergent
sequence is Cauchy, and a Cauchy sequence converges by completeness.)
So (2) says exactly that every sequence in $E$ has a $d_\alpha$-Cauchy
subsequence. It remains to recall why, for a pseudometric space such as
$(E,d_\alpha)$, this is equivalent to total boundedness.

Suppose $d_\alpha$ is totally bounded and let $(u_k)$ be a sequence in $E$.
Finitely many $d_\alpha$-balls of radius $1$ cover $E$, so one of them
contains $u_k$ for infinitely many $k$; let $(u^{(1)}_k)$ be that
subsequence. Inductively, finitely many balls of radius $1/m$ cover $E$, so
$(u^{(m-1)}_k)$ has a subsequence $(u^{(m)}_k)$ lying in one ball of
radius $1/m$. The diagonal sequence $v_j:=u^{(j)}_j$ is a subsequence of
$(u_k)$, and for $i,j\ge m$ both $v_i$ and $v_j$ lie in the same ball of
radius $1/m$, so $d_\alpha(v_i,v_j)<2/m$. Thus $(v_j)$ is $d_\alpha$-Cauchy.

Conversely, suppose $d_\alpha$ is not totally bounded. Then for some
$\epsilon>0$ no finite set of $d_\alpha$-balls of radius $\epsilon$ covers
$E$. Choose $u_1\in E$ and, inductively, $u_k\in E$ with
$d_\alpha(u_k,u_i)\ge\epsilon$ for all $i<k$; this is possible because the
balls of radius $\epsilon$ around $u_1,\dots,u_{k-1}$ do not cover $E$.
Then $d_\alpha(u_i,u_k)\ge\epsilon$ for all $i\ne k$, so no subsequence of
$(u_k)$ is $d_\alpha$-Cauchy, and (2) fails. Hence $(2)\iff(4)$.
\end{proof}

\subsection{Compactifications via Completions}

\begin{proposition}\label{completion}
If $\alpha \in \mathcal B(E)$
then
\begin{enumerate}
\item The completion of the pseudometric space
$(E,d_\alpha)$ gives a compact group
$G_\alpha$ and a continuous homomorphism
$\psi : E \to G_\alpha$ with a dense image.
$\psi$ induces a foliation of $G_\alpha$
whose leaves are the cosets of the subgroup
$\psi(E) \subset G_\alpha.$

\item $\psi$ is injective iff $P(\alpha) = \{0\}.$
If $P(\alpha) \cong \Z^n$ then
$G_\alpha = E/P(\alpha) \cong \T^n.$

\item The pseudometric
$d_\alpha$ on $E$ defines a metric on $G_\alpha,$ which we also denote by $d_\alpha,$
and

\begin{equation}\label{isometry}
	d_\alpha(u,v) = d_\alpha(\psi(u),\psi(v)).
\end{equation}

\item If $g \in G_\alpha$ then there exists
a sequence $u_j$ in $E$ such that
$\psi(u_j) \to g$ and then
$u_j \alpha$ is a Cauchy sequence so it
converges in $\mathcal B(E).$
The element it converges to depends only on $g$ so we denote it by $g\alpha.$

\item The set $\mathcal W := \overline {\psi(\Lambda_\alpha)}$
is a closed (hence compact) subset of $G_\alpha$ such that for
every $g \in G_\alpha$
\begin{equation}\label{Lambdag}
	\Lambda_{g\alpha} = \psi^{-1}(\mathcal W + g).
\end{equation}

\item Locally $\mathcal W$ intersects each leaf of the
$\psi$-induced  foliation in a finite number of points:
for every $g\in G_\alpha$ and every bounded $B\subset E$ the set
$\{v\in B : g+\psi(v)\in \mathcal W\}$ is finite.

\item $\mathcal W$ is topologically transverse to the foliation, in the following
sense. There exists $R>0$ such that $\mathcal W+\psi\bigl(\overline{B(0,R)}\bigr)=G_\alpha$,
so $\mathcal W$ meets every leaf, and by (6) it meets every leaf in a locally finite set.
If moreover $\alpha\in\mathcal M_{ud}(E,r)$ for some $r>0$, then
\[
 \Phi : \mathcal W\times B(0,r/2)\to G_\alpha,\qquad \Phi(w,v):=w+\psi(v),
\]
is a homeomorphism onto an open subset of $G_\alpha$ (a flow box), which maps
each plaque $\{w\}\times B(0,r/2)$ into the leaf through $w$.

\item The function $\alpha$ can be extended to an upper semicontinuous multiplicity function
$\widetilde \alpha : G_\alpha \to \{0\}\cup\N$ so as to be compatible with $g\alpha$ for every
$g \in G_\alpha,$ namely
\begin{equation}\label{alphatilde}
 \widetilde\alpha\circ\psi=\alpha,
 \qquad
 (g\alpha)(v)=\widetilde\alpha\bigl(\psi(v)-g\bigr)
 \quad (g\in G_\alpha,\ v\in E),
\end{equation}
and $\mathcal W=\{h\in G_\alpha:\widetilde\alpha(h)\ge1\}$.
\end{enumerate}
\end{proposition}
\begin{proof}
Throughout, $\alpha\in\mathcal B(E)$ is fixed. We use two facts proved
at the start of the proof of Lemma \ref{BAPlem}: $u(v\beta)=(u+v)\beta$ and
$d_H(w\beta,w\gamma)=d_H(\beta,\gamma)$ for $u,v,w\in E$ and
$\beta,\gamma\in\mathcal M(E)$. By \eqref{ualpha},
$\Lambda_{w\beta}=\Lambda_\beta+w$.

\medskip\noindent\textbf{Step 0: two facts about $d_H$.}

(a) If $b$ enumerates $\beta$, then $b+u$ enumerates $u\beta$, because
$(u\beta)(x)=\beta(x-u)=|b^{-1}(x-u)|=|(b+u)^{-1}(x)|$. Using the
enumerations $b+u$, $b+v$ and $\sigma=\mathrm{id}$ in \eqref{dHeqn} gives
$d_H(u\beta,v\beta)\le|u-v|$. With $\beta=\alpha$ this is \eqref{tran}.

(b) (\emph{Tracking.}) Let $\beta,\gamma\in\mathcal M(E)$, $\varepsilon>0$ with
$d_H(\beta,\gamma)<\varepsilon$, and $x\in E$. Then
\begin{equation}\label{track}
 \beta(x)\ \le \sum_{y\in\Lambda_\gamma\cap B(x,\varepsilon)}\gamma(y).
\end{equation}
Indeed, let $b,c$ enumerate $\beta,\gamma$. By \eqref{dHeqn} and the symmetry
of $d_H$ there is a bijection $\sigma$ of $\N$ with
$|b-c\circ\sigma|_\infty<\varepsilon$. The $\beta(x)$ indices $k$ with
$b(k)=x$ satisfy $|c(\sigma(k))-x|<\varepsilon$, and $\sigma$ is injective, so
they give $\beta(x)$ distinct indices $i$ with $c(i)\in B(x,\varepsilon)$. The
number of such indices is the right side of \eqref{track}. In particular, if
$x\in\Lambda_\beta$ then $\Lambda_\gamma\cap B(x,\varepsilon)\neq\emptyset$.

\medskip\noindent\textbf{Step 1: the hull is compact and is the completion.}
Let $O_\alpha:=\{u\alpha:u\in E\}$ and let $\Omega_\alpha$ be its closure in
$(\mathcal M(E),d_H)$. By Step 0(a),
$d_H(u\alpha,v\alpha)=d_\alpha(u,v)\le|u-v|<\infty$. By
Lemma \ref{BAPlem}(4), $d_\alpha$ is totally bounded, that is, $O_\alpha$ is
totally bounded for $d_H$, and hence so is its closure $\Omega_\alpha$ (an
$\varepsilon/2$-net of $O_\alpha$ is an $\varepsilon$-net of $\Omega_\alpha$).
In particular $d_H$ is finite on $\Omega_\alpha$. By Lemma \ref{dHlem1},
$\Omega_\alpha$ is a closed subset of a complete space, hence complete. Being
complete and totally bounded, $\Omega_\alpha$ is compact.

By Lemma \ref{dalphalem}(1), $d_\alpha(u,v)=0$ iff $u-v\in P(\alpha)$, so the
metric space associated with the pseudometric space $(E,d_\alpha)$ is
$(E/P(\alpha),d_\alpha)$, and $u+P(\alpha)\mapsto u\alpha$ is a well-defined
isometry of it onto $O_\alpha$, which is dense in the complete space
$\Omega_\alpha$. Since completions are unique up to isometry, we take
\[
 G_\alpha:=\Omega_\alpha,\qquad \psi(u):=u\alpha\ \ (u\in E),
 \qquad d_\alpha:=d_H|_{G_\alpha\times G_\alpha}.
\]
Thus every $g\in G_\alpha$ is itself a multiset, and we write
$g\alpha:=g$ and $\Lambda_g:=\Lambda_{g\alpha}$. Part (4) below shows that this
agrees with the description of $g\alpha$ in the statement.

\medskip\noindent\textbf{Step 2: the group structure.}
On $O_\alpha$ put $u\alpha+v\alpha:=(u+v)\alpha$ and $-(u\alpha):=(-u)\alpha$.
These are well defined: if $u\alpha=u'\alpha$ and $v\alpha=v'\alpha$, then
$(u+v)\alpha=v(u\alpha)=v(u'\alpha)=(u'+v)\alpha=u'(v'\alpha)=(u'+v')\alpha$,
and $(-u)\alpha=(-u-u')(u'\alpha)=(-u-u')(u\alpha)=(-u')\alpha$. By translation
invariance of $d_H$,
\begin{align*}
 d_H\bigl((u+v)\alpha,(u'+v')\alpha\bigr)
 &\le d_H\bigl(v(u\alpha),v(u'\alpha)\bigr)+d_H\bigl(u'(v\alpha),u'(v'\alpha)\bigr)\\
 &= d_H(u\alpha,u'\alpha)+d_H(v\alpha,v'\alpha),
\end{align*}
and $d_H((-u)\alpha,(-u')\alpha)=d_H\bigl((u+u')((-u)\alpha),(u+u')((-u')\alpha)\bigr)
=d_H(u'\alpha,u\alpha)$. So addition and negation are uniformly continuous on
the dense subset $O_\alpha$ of the complete space $G_\alpha$, and extend uniquely
to continuous maps $G_\alpha\times G_\alpha\to G_\alpha$ and $G_\alpha\to G_\alpha$.
Associativity, commutativity, $g+\alpha=g$ and $g+(-g)=\alpha$ are equalities
between continuous maps that hold on a dense set, so they hold everywhere.
Hence $G_\alpha$ is a compact metrizable abelian topological group with
identity $0_{G_\alpha}=\alpha$. The same density argument shows that
$d_\alpha$ is translation invariant on $G_\alpha$:
$d_\alpha(g+k,h+k)=d_\alpha(g,h)$, and therefore
$d_\alpha(-g,-h)=d_\alpha(h,g)$ (add $g+h$ to both arguments).

We also need the relation between the group law and translation of
multisets: for $g\in G_\alpha$ and $w\in E$,
\begin{equation}\label{actionA}
 g+\psi(w)=w\,g .
\end{equation}
For fixed $w$, both sides are continuous in $g$ (the right side because
$\beta\mapsto w\beta$ is an isometry of $\mathcal M(E)$), and they agree on
$O_\alpha$, since $u\alpha+w\alpha=(u+w)\alpha=w(u\alpha)$. Hence they agree on
$G_\alpha$. In particular $\Lambda_{g+\psi(w)}=\Lambda_g+w$.

\medskip\noindent\textbf{(1)}
$\psi$ is a homomorphism by the definition of the addition, it is continuous
(indeed $1$-Lipschitz) by Step 0(a), and $\psi(E)=O_\alpha$ is dense. The cosets
$g+\psi(E)$, $g\in G_\alpha$, partition $G_\alpha$. Each coset is the image of
the continuous map $E\to G_\alpha$, $v\mapsto g+\psi(v)$, whose fibres are the
cosets of $\ker\psi=P(\alpha)$ (see (2)), and each coset is dense. These cosets
are the leaves of the $\psi$-induced foliation. (In the uniformly discrete
case, (7) provides local product charts for this partition.)

\medskip\noindent\textbf{(2)}
Translation by $-v$ is a bijection of $\mathcal M(E)$, so $\psi(u)=\psi(v)$
iff $u\alpha=v\alpha$ iff $(u-v)\alpha=\alpha$ iff $u-v\in P(\alpha)$. Thus
$\ker\psi=P(\alpha)$, and $\psi$ is injective iff $P(\alpha)=\{0\}$.
Now let $P(\alpha)\cong\Z^n$. As in the proof of
Lemma \ref{dalphalem}(4), $P(\alpha)=\Z v_1+\cdots+\Z v_n$ for a basis
$v_1,\dots,v_n$ of $E$. The linear isomorphism $E\to\R^n$ sending $v_i$ to the
$i$-th unit vector maps $P(\alpha)$ onto $\Z^n$, so $E/P(\alpha)\cong\T^n$ is
compact. $\psi$ induces a continuous injective homomorphism
$\bar\psi:E/P(\alpha)\to G_\alpha$. Its image is compact, hence closed, and it
contains the dense set $\psi(E)$, so $\bar\psi$ is onto. A continuous
bijection from a compact space onto a Hausdorff space is a homeomorphism, so
$G_\alpha\cong E/P(\alpha)\cong\T^n$.

\medskip\noindent\textbf{(3)}
$d_\alpha=d_H|_{G_\alpha\times G_\alpha}$ is a metric on $G_\alpha$ by
Lemma \ref{dHlem1} and Step 1, and for $u,v\in E$,
$d_\alpha(\psi(u),\psi(v))=d_H(u\alpha,v\alpha)=d_\alpha(u,v)$ by
\eqref{dalpha}. This is \eqref{isometry}. It is the unique continuous extension
of $d_\alpha$ to the completion.

\medskip\noindent\textbf{(4)}
Let $g\in G_\alpha$. Since $\psi(E)$ is dense, there are $u_j\in E$ with
$\psi(u_j)=u_j\alpha\to g$ in $d_H$. A convergent sequence is Cauchy, and the
limit is $g$, which depends only on $g$ and not on the sequence. Moreover
$g\in\mathcal M(E)$, and $g$ is BAP: for $\tau\in E$, \eqref{actionA} and
translation invariance give
\[
 d_H(\tau g,g)=d_\alpha\bigl(g+\psi(\tau),g\bigr)
 =d_\alpha\bigl(\psi(\tau),0_{G_\alpha}\bigr)=d_H(\tau\alpha,\alpha),
\]
so $P(g,\varepsilon)=P(\alpha,\varepsilon)$ for every $\varepsilon>0$. These
sets are relatively dense, so $g\alpha=g\in\mathcal B(E)$. For
$g=\psi(u)$ we recover $g\alpha=u\alpha$.

\medskip\noindent
We prove (8) before (5)--(7).

\medskip\noindent\textbf{(8)}
Define $\widetilde\alpha:G_\alpha\to\{0\}\cup\N$ by
$\widetilde\alpha(h):=(-h)(0)$, the multiplicity at $0$ of the multiset $-h$.
For $v\in E$, $-\psi(v)=(-v)\alpha$, so
$\widetilde\alpha(\psi(v))=((-v)\alpha)(0)=\alpha(v)$. For $g\in G_\alpha$ and
$v\in E$, by \eqref{actionA},
\[
 \widetilde\alpha\bigl(\psi(v)-g\bigr)=\bigl(g+\psi(-v)\bigr)(0)
 =\bigl((-v)g\bigr)(0)=g(v)=(g\alpha)(v).
\]
This proves \eqref{alphatilde}.

\emph{Upper semicontinuity.} Let $h\in G_\alpha$ and $\beta:=-h$. Since
$\Lambda_\beta$ is locally finite, there is $r>0$ with
$\Lambda_\beta\cap B(0,r)\subset\{0\}$. If $d_\alpha(h',h)<r$, then
$d_H(-h',-h)=d_\alpha(h,h')<r$, and \eqref{track} with $x=0$ gives
\[
 \widetilde\alpha(h')=(-h')(0)\le\sum_{y\in\Lambda_\beta\cap B(0,r)}\beta(y)
 =\beta(0)=\widetilde\alpha(h).
\]
So $\widetilde\alpha(h')\le\widetilde\alpha(h)$ on a neighbourhood of $h$. In
particular $\widetilde\alpha$ is upper semicontinuous, each set
$\{\widetilde\alpha\ge k\}$ is closed, and, $G_\alpha$ being compact,
$\widetilde\alpha$ is bounded. The equality
$\mathcal W=\{\widetilde\alpha\ge1\}$ is proved in (5).

\medskip\noindent\textbf{(5)}
Let $\widetilde{\mathcal W}:=\{h\in G_\alpha:\widetilde\alpha(h)\ge1\}$. By (8),
$\widetilde{\mathcal W}$ is closed, and $\psi(\Lambda_\alpha)\subset\widetilde{\mathcal W}$ because
$\widetilde\alpha(\psi(\lambda))=\alpha(\lambda)\ge1$. Hence
$\mathcal W=\overline{\psi(\Lambda_\alpha)}\subset\widetilde{\mathcal W}$.
Conversely, let $h\in\widetilde{\mathcal W}$, so $0\in\Lambda_{-h}$. Choose $u_j\in E$
with $\psi(u_j)\to h$ and put $\eta_j:=d_\alpha(\psi(u_j),h)+1/j\to0$. Then
$d_H\bigl((-u_j)\alpha,-h\bigr)=d_\alpha(-\psi(u_j),-h)<\eta_j$, and
\eqref{track} gives $x_j\in\Lambda_{(-u_j)\alpha}=\Lambda_\alpha-u_j$ with
$|x_j|<\eta_j$. Then $\lambda_j:=x_j+u_j\in\Lambda_\alpha$, and by Step 0(a)
\[
 d_\alpha\bigl(\psi(\lambda_j),h\bigr)\le|x_j|+d_\alpha\bigl(\psi(u_j),h\bigr)<2\eta_j\to0,
\]
so $h\in \mathcal W$. Thus $\mathcal W=\widetilde{\mathcal W}$. It is closed in the compact space
$G_\alpha$, hence compact. Finally, by \eqref{alphatilde}, for $g\in G_\alpha$
and $v\in E$,
\[
 v\in\Lambda_{g\alpha}\iff\widetilde\alpha(\psi(v)-g)\ge1\iff\psi(v)-g\in \mathcal W
 \iff v\in\psi^{-1}(\mathcal W+g),
\]
which is \eqref{Lambdag}. Applying \eqref{alphatilde} with $-g$ in place of
$g$ gives the following form, which we use below: for $g\in G_\alpha$ and
$y\in E$,
\begin{equation}\label{leafW}
 g+\psi(y)\in \mathcal W\iff y\in\Lambda_{-g},
 \qquad\text{and}\qquad
 \widetilde\alpha\bigl(g+\psi(y)\bigr)=(-g)(y).
\end{equation}

\medskip\noindent\textbf{(6)}
By \eqref{leafW}, $\{v\in E:g+\psi(v)\in \mathcal W\}=\Lambda_{-g}$, which is locally
finite (and infinite) because $-g\in\mathcal M(E)$. So for every bounded
$B\subset E$ the plaque $g+\psi(B)$ of the leaf through $g$ meets $\mathcal W$ in at
most $|\Lambda_{-g}\cap B|<\infty$ points. By the second part of
\eqref{leafW}, these points carry, with multiplicity $\widetilde\alpha$, exactly
the multiset $-g$ restricted to $B$.

\medskip\noindent\textbf{(7)}
\emph{$\mathcal W$ meets every leaf.} Let $K:=K(\alpha,1)$ be the compact set of
Definition \ref{BAPmultiset} and $R:=1+\max_{k\in K}|k|$. We claim that
$\Lambda_g\cap\overline{B(x,R)}\neq\emptyset$ for all $g\in G_\alpha$ and
$x\in E$.
First let $g=\alpha$. Fix $\lambda_0\in\Lambda_\alpha$ and write
$x-\lambda_0=\tau+k$ with $\tau\in P(\alpha,1)$ and $k\in K$. Since
$d_H(\tau\alpha,\alpha)<1$ and $\lambda_0+\tau\in\Lambda_{\tau\alpha}$,
\eqref{track} gives $\lambda\in\Lambda_\alpha$ with
$|\lambda-\lambda_0-\tau|<1$, so $|\lambda-x|<1+|k|\le R$.
Since $\Lambda_{u\alpha}=\Lambda_\alpha+u$, the claim holds for every
$g\in\psi(E)$. For general $g$, choose $\psi(u_j)\to g$ and
$\varepsilon_j:=d_\alpha(\psi(u_j),g)+1/j\to0$, and points
$y_j\in\Lambda_{u_j\alpha}$ with $|y_j-x|\le R$. By \eqref{track} there are
$z_j\in\Lambda_g$ with $|z_j-y_j|<\varepsilon_j$. These lie in the bounded set
$B(x,R+2)$ for large $j$, and $\Lambda_g$ is locally finite, so some $z$ equals
$z_j$ for infinitely many $j$. Then $|z-x|<R+\varepsilon_j$ for infinitely
many $j$, so $|z-x|\le R$.
Now let $g\in G_\alpha$. By the claim applied to $-g$ and $x=0$ there is
$y\in\Lambda_{-g}$ with $|y|\le R$. By \eqref{leafW}, $g+\psi(y)\in \mathcal W$, so
$g\in \mathcal W+\psi(-y)\subset \mathcal W+\psi\bigl(\overline{B(0,R)}\bigr)$.

\emph{Flow boxes in the uniformly discrete case.} Let
$\alpha\in\mathcal M_{ud}(E,r)$. Every translate $u\alpha$ lies in
$\mathcal M_{ud}(E,r)$, and by Lemma \ref{dHlem1} this set is closed, so
$G_\alpha\subset\mathcal M_{ud}(E,r)$. $\Phi$ is continuous.

\emph{$\Phi$ is injective.} Let $w+\psi(v)=w'+\psi(v')$ with $w,w'\in \mathcal W$ and
$|v|,|v'|<r/2$, and put $x:=v-v'$, so $|x|<r$ and $w'=w+\psi(x)$. By
\eqref{leafW} with $g=w$: $w+\psi(0)\in \mathcal W$ gives $0\in\Lambda_{-w}$, and
$w+\psi(x)\in \mathcal W$ gives $x\in\Lambda_{-w}$. Since
$-w\in\mathcal M_{ud}(E,r)$, $x=0$. Hence $v=v'$ and $w=w'$.

\emph{The image is open.} For $g\in G_\alpha$ and $|v|<r/2$, \eqref{leafW}
gives $g-\psi(v)\in \mathcal W$ iff $-v\in\Lambda_{-g}$. Hence
\[
 V:=\Phi\bigl(\mathcal W\times B(0,r/2)\bigr)=\{g\in G_\alpha:\Lambda_{-g}\cap B(0,r/2)\neq\emptyset\}.
\]
Let $g\in V$, $x\in\Lambda_{-g}$ with $|x|<r/2$, and
$\eta:=r/2-|x|$. If $d_\alpha(g',g)<\eta$, then $d_H(-g,-g')<\eta$, and
\eqref{track} gives $x'\in\Lambda_{-g'}$ with $|x'-x|<\eta$, so $|x'|<r/2$ and
$g'\in V$. So $V$ is open.

\emph{The inverse is continuous.} For $g\in V$, two points of $\Lambda_{-g}$ in
$B(0,r/2)$ are at distance $<r$, so there is exactly one such point, $x(g)$,
and $\Phi^{-1}(g)=\bigl(g+\psi(x(g)),-x(g)\bigr)$. Let $g_j\to g$ in $V$. By
\eqref{track} there are $x_j'\in\Lambda_{-g_j}$ with
$|x_j'-x(g)|<d_\alpha(g_j,g)+1/j\to0$. For large $j$, $|x_j'|<r/2$, so
$x_j'=x(g_j)$. Hence $x(g_j)\to x(g)$, and since $\psi$ and the group
operations are continuous, $\Phi^{-1}(g_j)\to\Phi^{-1}(g)$. Thus $\Phi$ is a
homeomorphism of $\mathcal W\times B(0,r/2)$ onto the open set $V$. Clearly
$\Phi(\{w\}\times B(0,r/2))\subset w+\psi(E)$.
Finally, the translates $V+\psi(u)$, $u\in E$, cover $G_\alpha$: given $g$,
pick $y\in\Lambda_{-g}$ and $u:=-y$; then $0\in\Lambda_{-g}+u=\Lambda_{-(g-\psi(u))}$,
so $g-\psi(u)\in V$. So $G_\alpha$ is covered by flow boxes
$\mathcal W\times B(0,r/2)$ in which the leaves are the plaques.

Without uniform discreteness, $\Phi$ is still finite-to-one: by
\eqref{leafW}, $\Phi^{-1}(g)\cap\bigl(\mathcal W\times B(0,\rho)\bigr)$ is in bijection with
$\Lambda_{-g}\cap B(0,\rho)$, which is finite. But $\Phi$ need not be injective
on any $\mathcal W\times B(0,\rho)$, since points of $\Lambda_g$ can merge in the limit
(see the first example in the remark after the proof of Lemma \ref{dHlem1}).
\end{proof}

\section{An Indecomposable BAP Multiset}\label{Section 4}

\subsection{A Genus \texorpdfstring{$2$}{2} Surface in \texorpdfstring{$\T^4$}{T4} Transverse to a Linear Foliation}\label{subsec:genus2}
Is it possible to embed a compact genus $2$ surface in $\T^4$ whose
projection onto the first two coordinates is a degree-$2$ surjection
with $2$ ramification points of index $2$ and $2$ branch points, and
which is ``topologically transverse'' to every leaf of a linear foliation
close to the vertical fibres $\{x\}\times\T^2$, in the sense that every
leaf meets the surface in isolated points of intersection index $1$ or $2$,
with index $2$ only at the ramification points?

A smooth surface cannot do this: at a ramification point a smooth $\Sigma$
is tangent to the vertical fibre, and a generic tilt of the leaves turns
the tangency into a small closed curve of fold points, whose image in the
space of leaves is a deltoid (a curve with three cusps); leaves inside it
meet $\Sigma$ in $4$ points, three of index $+1$ and one of index $-1$.
We therefore replace the smooth square root by a Lipschitz one, which is
conical at the ramification points.

\paragraph{The function $g$.}
Define $g : \T^2 \to \C$ by
$$
g(x_1, x_2) = (\cos 2\pi x_1 + \cos 2\pi x_2 - 3/2) + i \sin 2\pi x_2 ,
\qquad h := g/64 .
$$
The imaginary part vanishes only when $x_2 = 0$ or $x_2 = 1/2$.
At $x_2 = 1/2$ the real part is $\cos 2\pi x_1 - 5/2$, which is never $0$.
At $x_2 = 0$ the real part vanishes exactly when $\cos 2\pi x_1 = 1/2$,
that is, $x_1 = \pm 1/6$. So $g$ has exactly two zeros, at $(\pm 1/6, 0)$.
Write $g = u + iv$ with $u := \operatorname{Re} g$ and
$v := \operatorname{Im} g$, and identify $\C$ with $\R^2$ via
$u + iv \mapsto (u,v)$. The Jacobian of $g$, whose rows are the
gradients of $u$ and $v$, is
$$
Dg(x) = \begin{pmatrix}
\partial u/\partial x_1 & \partial u/\partial x_2 \\
\partial v/\partial x_1 & \partial v/\partial x_2
\end{pmatrix}
= \begin{pmatrix}
-2\pi \sin 2\pi x_1 & -2\pi \sin 2\pi x_2 \\
0 & 2\pi \cos 2\pi x_2
\end{pmatrix}.
$$
Both zeros lie on $x_2 = 0$, where $\sin 2\pi x_2 = 0$ and
$\cos 2\pi x_2 = 1$, so the off-diagonal entries vanish there and
$$
Dg(\pm 1/6, 0)
= \begin{pmatrix} -2\pi \sin(\pm\pi/3) & 0 \\ 0 & 2\pi \end{pmatrix}
= \begin{pmatrix} \mp \pi\sqrt 3 & 0 \\ 0 & 2\pi \end{pmatrix}.
$$
(Because this matrix is diagonal, it is the same whether the rows or the
columns of the Jacobian are taken to be the gradients of $u$ and $v$.)
Since $\det Dg(\pm 1/6, 0) = \mp 2\pi^2\sqrt 3 \ne 0$, both zeros are
transverse, with local degree $-1$ at $(1/6,0)$ and
$+1$ at $(-1/6,0)$. (This is forced: the local degrees of the zeros of a
smooth function $\T^2 \to \C$ sum to $0$.) We also record the global bound, obtained from the full Jacobian
$Dg(x)$ above, whose squared Frobenius norm is
$4\pi^2(\sin^2 2\pi x_1 + \sin^2 2\pi x_2 + \cos^2 2\pi x_2)$:
$$
\|Dg\| \le \|Dg\|_{F} = 2\pi\sqrt{\sin^2 2\pi x_1 + 1} \le 2\pi\sqrt 2 ,
\qquad\text{so}\qquad
L := \sup_{\T^2} \|Dh\| \le \frac{\pi\sqrt 2}{32} < 0.14 ,
$$
and $|g| \le \sqrt{3.5^2 + 1} < 3.7$, so $|h| < 0.06$.

\paragraph{The two-valued function $W$.}
For $x \in \T^2$ let $W(x)$ be the set of complex square roots of the
complex number $|h(x)|\,h(x)$:
$$
W(x) := \{ w \in \C : w^2 = |h(x)|\, h(x) \}
= \bigl\{\, \pm\, |h(x)|\, e^{i\theta(x)/2} \,\bigr\},
\qquad \theta(x) := \arg h(x).
$$
The argument $\theta(x)$ is defined only modulo $2\pi$, but changing it by
$2\pi$ only swaps the two signs, so the set $W(x)$ is well defined. Thus
$W(x)$ has two elements when $h(x) \neq 0$ and $W(x) = \{0\}$ at the two
zeros of $h$. We call $W$ a two-valued function on $\T^2$; near any point
where $h \neq 0$ it splits into two continuous (indeed smooth)
single-valued branches $W_+$ and $W_- = -W_+$. Note that $|w| = |h(x)|$ for every
$w \in W(x)$, whereas the ordinary square root of $h$ would have modulus
$|h(x)|^{1/2}$; the reason for this choice is explained below.

\paragraph{The target torus as $\C/(\Z + i\Z)$.}
Write $\T^4 = \T^2 \times \T^2$ with points $(x, y)$,
$x = (x_1, x_2)$, $y = (y_1, y_2)$. The base coordinates $x$ are the
arguments of $g$, $h$ and $W$. The fibre coordinates $y$ will record the
values of $W$: the surface $\Sigma$ below is the graph of $W$. Let
$\Lambda := \Z + i\Z \subset \C$. The map
$$
\T^2 \to \C/\Lambda, \qquad (y_1, y_2) + \Z^2 \mapsto y_1 + i y_2 + \Lambda,
$$
is an isomorphism of topological groups, so we identify the fibre torus
with $\C/\Lambda$. Let $\pi_\Lambda : \C \to \C/\Lambda$ be the quotient
map. Strictly, $g$ and $h$ take values in $\C$, not in a torus. They are
well defined on the base $\T^2$ because $\cos 2\pi x_j$ and
$\sin 2\pi x_j$ have period $1$ in each variable. Composing with
$\pi_\Lambda$ turns $h$ and the branches of $W$ into maps
$\T^2 \to \C/\Lambda$. Every class in $\C/\Lambda$ has a unique
representative $w$ in the fundamental square
$$
D_\Lambda := \{ y_1 + i y_2 : y_1, y_2 \in (-1/2, 1/2] \},
$$
and $\pi_\Lambda$ restricted to the open disc $\{|w| < 1/2\}$ is
injective, since two points of that disc differ by less than $1$. Below
we show that all relevant values satisfy $|w| < 0.06$, so nothing is lost
by computing in $\C$ and then reducing modulo $\Lambda$. The choice of
representative matters, because squaring is not well defined on
$\C/\Lambda$: $(w + 1)^2 = w^2 + 2w + 1 \not\equiv w^2$ in general. For
this reason the defining equation of $\Sigma$ is imposed on the
representative $w \in D_\Lambda$ of $y$.

\paragraph{The surface.}
For $y \in \T^2 \cong \C/\Lambda$ let $w = y_1 + i y_2 \in D_\Lambda$ be
its representative, that is, $y_1, y_2 \in (-1/2, 1/2]$, and let
$$
\Sigma :=
\{(x_1, x_2, y_1, y_2) \in \T^4 : (y_1 + i y_2)^2 = |h(x_1,x_2)|\, h(x_1,x_2) \}.
$$
Taking absolute values gives $|w| = |h(x)| < 0.06$, so all solutions stay
well away from the boundary of $D_\Lambda$, where $y_1 = 1/2$ or
$y_2 = 1/2$. Therefore $\Sigma$ is a closed subset of $\T^4$, and it is
contained in $\T^2 \times \pi_\Lambda(\{|w| < 0.06\})$.
Over a point $x$ the solutions $w$ are, by definition, exactly the
elements of $W(x)$, so $\Sigma = \{(x,y) : y \in \pi_\Lambda(W(x))\}$ is
the graph of the two-valued function $W$. Compared with the smooth surface $w^2 = h$, the modulus
$|h|^{1/2}$ is replaced by $|h|$ while the argument is still halved.
Equivalently $W = V \circ h$, where $V(re^{i\phi}) = r e^{i\phi/2}$
(two-valued). In polar coordinates $V$ is $(r,\phi) \mapsto (r, \phi/2)$,
so off $0$ its differential has singular values $1$ and $1/2$. Hence
\begin{equation}\label{eq:DWbound}
\|DW\| \le \|Dh\| \le L \qquad\text{at every point of } \Sigma
\text{ with } h \neq 0 .
\end{equation}

\paragraph{$\Sigma$ is smooth away from two points.}
Let $F := w^2 - |h|h$. Where $h \ne 0$ the function $|h|h$ is smooth and
$w \ne 0$, so $dF = 2w\,dw - d(|h|h)$ is surjective onto $\C$, because
multiplication by $w \neq 0$ is invertible. Locally $\Sigma$ is the graph
of a smooth branch of $W$, with tangent planes
$T\Sigma = \{(\xi, DW\,\xi) : \xi \in \R^2\}$.

\paragraph{$\Sigma$ is a Lipschitz surface with two conical points.}
Let $x_0$ be a zero of $h$. Then $h$ is a diffeomorphism near $x_0$, and
near $(x_0, 0)$
$$
\Sigma = \{ (x, w) : h(x) = Q(w) \},
\qquad Q(w) := \frac{w^2}{|w|}, \quad Q(0) = 0 .
$$
In polar coordinates $Q(\rho e^{i\vartheta}) = \rho e^{2i\vartheta}$, so
$Q$ is Lipschitz, and off $0$ its differential has singular values $1$
(radial) and $2$ (angular). The map
$w \mapsto (h^{-1}(Q(w)), w)$ is a bi-Lipschitz homeomorphism from a disc
onto a neighbourhood of $(x_0,0)$ in $\Sigma$. So $\Sigma$ is a
topological surface, Lipschitz everywhere and smooth except at the two
points $q_\pm := (\pm 1/6, 0, 0, 0)$. At each $q_\pm$ it is a cone (the
tangent cone is $\{(H^{-1}\rho e^{2i\vartheta}, \rho e^{i\vartheta})\}$
with $H = Dh(x_0)$), and that cone meets the vertical plane
$\{x = 0\}$ only at the origin.

\paragraph{The projection is $2$-to-$1$ with two branch points.}
Let $p(x,y) = x$. Over a point with $h(x) \ne 0$ there are two points of
$\Sigma$, and over each of the two zeros there is one. Around each zero
$h$ winds $\pm 1$ times, so $e^{i\theta/2}$ changes sign, and going
around the zero swaps the two points. So $p|_\Sigma$ is a connected
double cover branched over $(\pm 1/6, 0)$, with ramification points
$q_\pm$.

\paragraph{$\Sigma$ has genus $2$.}
$\Sigma \setminus \{q_\pm\}$ is a connected double cover of
$\T^2 \setminus \{(\pm1/6,0)\}$. Orient it by pulling back the
orientation of $\T^2$ along the local diffeomorphism $p$. The orientation
extends across the two conical points, because a neighbourhood of each is
a disc. Hence $\Sigma$ is a closed orientable topological surface with
$$
\chi(\Sigma) = 2\chi(\T^2) - 2 = -2 ,
$$
so it has genus $2$. With this orientation $p|_\Sigma$ has degree $+2$.
It lies in $\T^2 \times \pi_\Lambda(\{|w| < 0.06\})$.

\paragraph{The linear foliation.}
Let $A = \begin{pmatrix} a & b \\ c & d \end{pmatrix}$ and
$$
M = \begin{pmatrix} a & b \\ c & d \\ 1 & 0 \\ 0 & 1 \end{pmatrix},
\qquad
\mathcal L_z := \{ z + Mt \bmod \mathbb{Z}^4 : t \in \R^2 \}, \quad z \in \T^4 .
$$
The leaves $\mathcal L_z$ are parallel to the plane
$P = \{(At, t)\}$, which is close to the vertical plane $\{0\} \times \R^2$
when $\|A\|$ is small. If the rows of $M$ are linearly independent over
$\mathbb{Q}$, that is, $M^{\mathsf T} k \ne 0$ for all
$k \in \mathbb{Z}^4 \setminus \{0\}$, then every leaf is dense. Orient $\T^4$ by
$dx_1 \wedge dx_2 \wedge dy_1 \wedge dy_2$, each leaf by $t$, and $\Sigma$
as above.

\paragraph{Proposition.}
\emph{Suppose $\|A\|\,L < 1$; for example $\|A\| < 32/(\pi\sqrt 2) \approx 7.2$.
Then for every $z \in \T^4$ the leaf $\mathcal L_z$ meets $\Sigma$ in a
discrete set of points, and:
\begin{enumerate}
\item at every intersection point other than $q_\pm$, the leaf is transverse
      to $\Sigma$ and the intersection index is $+1$;
\item if $\mathcal L_z$ passes through $q_+$ or $q_-$, the intersection index
      there is $+2$;
\item a leaf passing at small offset $u$ from $q_\pm$ (defined below) meets
      $\Sigma$ near $q_\pm$ in exactly two points, each of index $+1$; their
      distance to $q_\pm$ is $O(|u|)$, so they converge to $q_\pm$ as $u \to 0$.
\end{enumerate}
In particular, the pull-back
$S_z := \{ t \in \R^2 : z + Mt \in \Sigma \}$, counted with intersection
index, is a multiset with multiplicities in $\{1,2\}$, and multiplicity $2$
occurs exactly at parameters $t$ with $z + Mt = q_\pm$.}

\paragraph{Proof.}
(1) Let $(x,w)$ be a point of $\Sigma$ other than $q_\pm$. A common tangent
vector of $\Sigma$ and the leaf would have the form
$(\xi, DW\,\xi) = (At, t)$, so $\xi = A\,DW\,\xi$. By \eqref{eq:DWbound},
$\|A\,DW\| \le \|A\| L < 1$, which forces $\xi = 0$ and then $t = 0$. So the
intersection is transverse. Its index is the sign of
$$
\det\begin{pmatrix} I & A \\ DW & I \end{pmatrix} = \det(I - DW\,A) ,
$$
which is positive, because $\det(I - sDW\,A) \ne 0$ for all $s \in [0,1]$.

(2), (3) Fix a zero $x_0$ of $h$, put $H = Dh(x_0)$, and write
$z = (z_x, z_y)$. Use $w$ as a coordinate on $\Sigma$ near $(x_0,0)$. The
leaf point $(z_x + At, z_y + t)$ equals $(h^{-1}(Q(w)), w)$ exactly when
$t = w - z_y$ and
$$
G(w) := h^{-1}(Q(w)) - x_0 - A w = u ,
\qquad u := z_x - A z_y - x_0 .
$$
Here $u = 0$ exactly when the leaf passes through $(x_0, 0)$. For $w \ne 0$,
the smallest singular value of $D(h^{-1}\circ Q)(w)$ is at least
$1 \cdot \|Dh\|^{-1} \ge 1/L$, so
$$
\sigma_{\min}(DG(w)) \ge 1/L - \|A\| > 0 ,
$$
and $G$ is a local diffeomorphism on a punctured disc. Write
$G = G_0 + E$, where $G_0(w) = H^{-1}Q(w) - Aw$ is positively homogeneous
of degree $1$ with $|G_0(w)| \ge (1/L - \|A\|)\,|w|$, and $E(w) = o(|w|)$.
So for small $\rho > 0$, $G$ has no zeros on $|w| = \rho$, and its winding
number there equals that of $G_0$. The homotopy $H^{-1}Q(w) - sAw$,
$s \in [0,1]$, never vanishes for $w \ne 0$, so this winding number equals
that of $H^{-1}Q$, namely $2\operatorname{sign}\det H = \pm 2$. Thus $G$ is
open and discrete near $0$, with local degree $\pm 2$ at $0$. By
Sto\"ilow's theorem (\cite{stoilow}, p.~372; see also
\cite{luisto}, Theorem~1.3) it is topologically conjugate to $w \mapsto w^2$ or
$w \mapsto \overline w^{\,2}$. Hence for small $u \ne 0$ the equation
$G(w) = u$ has exactly two solutions, both satisfying
$|w| \le |u|/(1/L - \|A\| - o(1))$, and for $u = 0$ it has the single
solution $w = 0$. Each solution with $w \ne 0$ is a transverse
intersection of index $+1$ by part (1). The index at $q_\pm$ is the sum of
the indices of the two nearby points, namely $+2$.
\hfill$\square$

\paragraph{Continuity of $z\mapsto S_z$.}
The points of $S_z$ are counted with intersection index, and clearly
$S_{z+Ms}=S_z-s$ for $z\in\T^4$ and $s\in\R^2$.

\begin{lemma}\label{Scont}
Suppose $\|A\|\,L<1$. Then $S_z\in\mathcal M(\R^2)$ for every $z\in\T^4$, and
for all $z\in\T^4$ and $u,v\in\R^2$
\begin{equation}\label{SLip}
 d_H\bigl(S_{z+(u,v)},S_z\bigr)\le\frac{L\,|u|+|v|}{1-\|A\|L} .
\end{equation}
In particular $z\mapsto S_z$ is a Lipschitz map from $\T^4$ into
$(\mathcal M(\R^2),d_H)$.
\end{lemma}

\begin{proof}
For $\sigma=(x,y)\in\Sigma$ let $w(\sigma)\in D_\Lambda$ be the representative
of $y$. It depends continuously on $\sigma$, since $|w(\sigma)|<0.06$. Put
$p_s(\sigma):=x-sAw(\sigma)\in\T^2$ for $s\in[0,1]$, and $p^\prime:=p_1$.

\emph{Step 1: the fibres of $p^\prime$.} The maps $p_s$ are a homotopy from
$p|_\Sigma$ to $p^\prime$, so $\deg p^\prime=\deg p|_\Sigma=2$. At a point
$\sigma\ne q_\pm$ use $x$ as a coordinate on $\Sigma$. Then $p^\prime=x-AW(x)$ for a
smooth branch $W$, and $\det(I-A\,DW)=\det(I-DW\,A)>0$ by part (1) of the
Proposition. So $p^\prime$ is a local diffeomorphism at $\sigma$ of local degree
$1$. Near $q_\pm$ we have $p^\prime=x_0+G(w)$ with $G$ as in the proof of
the Proposition, so $q_\pm$ is an isolated point of its fibre, of local degree
$2$. In both cases the local degree is the intersection index at
$\sigma$ of $\Sigma$ with the leaf through $\sigma$. The fibres of
$p^\prime$ are compact and discrete, hence finite, and the local degrees over
each fibre add up to $2$. So each fibre consists of two points of local
degree $1$, or of one of the points $q_\pm$. For $c\in\R^2$ let
$w_1(c),w_2(c)$ be the values of $w(\sigma)$ at the points $\sigma$ of the
fibre of $p^\prime$ over $c\bmod\Z^2$, listed with multiplicity; so
$w_1(c)=w_2(c)=0$ if the fibre is $\{q_+\}$ or $\{q_-\}$.

\emph{Step 2: a formula for $S_{(c,0)}$.} Let $c\in\R^2$, and write $t\in\R^2$
as $t=n+w$ with $n\in\Z^2$ and $w\in D_\Lambda$. Then $(c,0)+Mt\in\Sigma$ iff
$\sigma:=(c+At,t)\bmod\Z^4$ lies on $\Sigma$, and then $w(\sigma)=w$ and
$p^\prime(\sigma)=c+At-Aw=c+An$. Conversely, every $\sigma\in\Sigma$ with
$p^\prime(\sigma)=c+An$ arises in this way from $t=n+w(\sigma)$. Hence
$S_{(c,0)}$ is the multiset of the points
\begin{equation}\label{Senum}
 n+w_j(c+An),\qquad n\in\Z^2,\ j\in\{1,2\},
\end{equation}
counted with multiplicity. Since $|w_j|<0.06$, it is infinite and
locally finite, so $S_{(c,0)}\in\mathcal M(\R^2)$.

\emph{Step 3: the pairs $\{w_1(c),w_2(c)\}$ are Lipschitz in $c$.} Let
$B\subset\R^2$ be the discrete set of points that lie over $(\pm1/6,0)$. By
Step 1, $p^\prime$ restricts to a two-sheeted covering of the complement of
$\{(\pm1/6,0)\}$, so along a path in $\R^2\setminus B$ the functions $w_1,w_2$
can be chosen smooth. They satisfy $w_j(c)=W(c+Aw_j(c))$ with a smooth branch
$W$, and differentiation gives $Dw_j=(I-DW\,A)^{-1}DW$. Hence, by
\eqref{eq:DWbound},
\[
 \|Dw_j\|\le C:=\frac{L}{1-\|A\|L} .
\]
If $c$ tends to a point of $B$, then $w_1(c)$ and $w_2(c)$ tend to $0$, because
$\Sigma$ is compact and the fibre over that point is $\{q_+\}$ or $\{q_-\}$.
A segment contains only finitely many points of $B$. So along the segment from
$c$ to $c^\prime$ there is a continuous choice of $w_1,w_2$, and it is Lipschitz with constant
$C$. Thus the pairs at the two ends can be labelled so that
\begin{equation}\label{pairLip}
 |w_j(c^\prime)-w_j(c)|\le C\,|c^\prime-c|,\qquad j=1,2 .
\end{equation}

\emph{Step 4: conclusion.} Let $c,c^\prime\in\R^2$. For each $n\in\Z^2$ apply
\eqref{pairLip} to $c+An$ and $c^\prime+An$, and match the points
$n+w_j(c+An)$ and $n+w_j(c^\prime+An)$. By \eqref{Senum} this is a bijection between
enumerations of $S_{(c,0)}$ and $S_{(c^\prime,0)}$ that moves every point by at most
$C|c^\prime-c|$, so $d_H(S_{(c,0)},S_{(c^\prime,0)})\le C|c^\prime-c|$.

Now let $z\in\T^4$ be the class of $(a,b)\in\R^2\times\R^2$. Since
$(a,b)=(a-Ab,0)+Mb$, we have $S_z=S_{(a-Ab,0)}-b\in\mathcal M(\R^2)$, and
likewise $S_{z+(u,v)}=S_{(a+u-A(b+v),0)}-b-v$. The first arguments differ by
$u-Av$, and $d_H$ is translation invariant. A translation by $v$ moves every
point by $|v|$, so
\[
 d_H(S_{z+(u,v)},S_z)\le C\,|u-Av|+|v|
 \le C\,|u|+\bigl(C\|A\|+1\bigr)|v| .
\]
Since $C\|A\|+1=1/(1-\|A\|L)$, this is \eqref{SLip}.
\end{proof}

\paragraph{Remarks.}
\begin{enumerate}
\item \emph{What ``topologically transverse'' can mean.} No closed surface
      $\Sigma' \subset \T^4$ of genus $2$ can meet the leaves of such a
      foliation in isolated points of index $1$ only, whatever the matrix
      $A$ is. Indeed, the map $(x,y)\mapsto x-Ay$ is defined locally on
      $\T^4$, up to translations of $\R^2$, and it is constant exactly along
      the local leaves. Let $f$ be its restriction to a small open subset
      of $\Sigma'$. The points of $\Sigma'$ are isolated in the fibres of
      $f$, and the local degree of $f$ at a point is the intersection index
      there. If all these indices are $1$, then near each point $\sigma$ the map $f$ takes
      every value close to $f(\sigma)$ exactly once, since the
      local degrees over a value add up to $1$. So the maps $f$ are local
      homeomorphisms, and they form an atlas of $\Sigma'$ whose coordinate
      changes are translations. A constant vector field on $\R^2$ then
      defines a vector field without zeros on the closed surface
      $\Sigma'$, so $\chi(\Sigma')=0$ by the Poincar\'e--Hopf theorem,
      a contradiction.

      If the indices are only assumed to be positive, then by Sto\"ilow's
      theorem $f$ is topologically conjugate to
      $\zeta\mapsto\zeta^\mu$ or $\zeta\mapsto\overline\zeta^{\,\mu}$ near a
      point of index $\mu$, and the same vector field has a singularity of
      index $1-\mu$ there. Hence $\sum(\mu-1)=-\chi(\Sigma')=2$, where the sum
      is over all points of $\Sigma'$. So either two points of index $2$
      or one point of index $3$ are forced, and $\Sigma$ realizes the
      first case. For $A=0$ this is the
      Riemann--Hurwitz formula for $p|_{\Sigma'}$ (see
      \cite{farkas}, Chapter~I).
\item \emph{Why the Lipschitz modification is needed.} For the smooth
      surface $w^2 = h$ we have $W = \pm h^{1/2}$, and
      $\|DW\| \sim |x - x_0|^{-1/2}$ is unbounded. Any tilt $A$ that is not
      complex-linear in suitable coordinates then dominates near $x_0$, and
      the ramification point breaks into a fold curve. Replacing
      $|h|^{1/2}$ by $|h|$ makes $W$ Lipschitz, and the bound \eqref{eq:DWbound} is
      exactly what the proof uses.
\item \emph{Almost periodicity.} Two simple intersection points merge into
      one double point exactly at $q_\pm$, and $z \mapsto S_z$ is
      continuous into multisets by Lemma~\ref{Scont}. Also
      $S_{z + Ms} = S_z - s$. So for $f \in C_c(\R^2)$,
      $\sum_{t \in S_0} f(\tau + t) = F(M\tau)$ with $F \in C(\T^4)$. Thus
      $S_0$ is a Bohr almost periodic multiset, with frequencies in
      $M^{\mathsf T}\mathbb{Z}^4$. Since the dense leaf passes arbitrarily close to
      $q_\pm$, $S_0$ contains pairs of points at arbitrarily small distance,
      so it is not uniformly discrete. Its density is
      $\int_{\T^2} \sum_{\pm} \det(I - D W_\pm A)\,dx = 2$, because the
      terms linear in $A$ cancel ($W_- = -W_+$), and
      $\det A \int_\Sigma W^{*}(dy_1\wedge dy_2) = 0$ since $W$ maps the
      closed surface $\Sigma$ into a disc.
\end{enumerate}

\begin{figure}[ht]
\centering
\includegraphics[width=\textwidth]{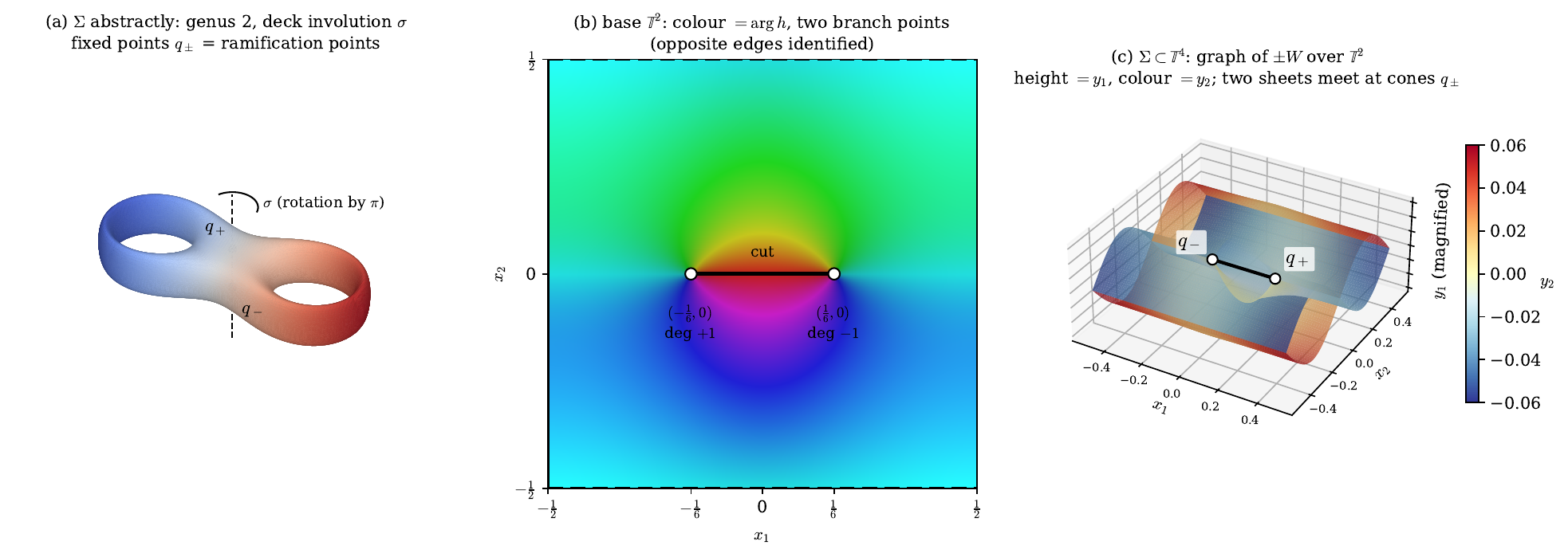}
\caption{(a) $\Sigma$ as an abstract genus $2$ surface; the deck
involution $\sigma$ (rotation by $\pi$) fixes the two ramification points
$q_\pm$. (b) The base $\T^2$ coloured by $\arg h$, with the branch points
$(\pm 1/6,0)$ of local degree $\mp 1$ and the cut joining them.
(c) $\Sigma\subset\T^4$ as the graph of the two-valued function
$W=\pm|h|e^{i\theta/2}$ over $\T^2$: height $y_1$ (magnified), colour $y_2$.
The two sheets meet only at the conical points $q_\pm$.}
\label{fig:genus2T4}
\end{figure}

\subsection{Proof of Indecomposability}

Fix $A$ with $\|A\|\,L<1$ such that the rows of $M$ are linearly independent
over $\Q$, and let $S_z$, $z\in\T^4$, be the multisets of the Proposition in
Section~\ref{subsec:genus2}. Put $\alpha:=S_0$ and $Q:=\{q_+,q_-\}$.

\begin{mainthm}\label{theorem 2}
With the notation above:
\begin{enumerate}
\item $\alpha\in\mathcal B(\R^2)$, the map $\Theta:\T^4\to G_\alpha$,
$\Theta(z):=S_{-z}$, is a topological isomorphism with
$\Theta(Mu)=\psi(u)$ for $u\in\R^2$, and so $\alpha$ is of toral type $4$.
\item $\alpha$ is not a finite sum of uniformly discrete BAP multisets:
there are no $k\in\N$, $r>0$ and
$\alpha_1,\dots,\alpha_k\in\mathcal B_{ud}(\R^2,r)$ with
$\alpha=\alpha_1+\cdots+\alpha_k$.
\end{enumerate}
\end{mainthm}

\begin{proof}
\textbf{(1)} By Lemma~\ref{Scont}, $z\mapsto S_z$ is continuous into
$(\mathcal M(\R^2),d_H)$,
and $S_{z+Ms}=S_z-s$, so $u\alpha=S_0+u=S_{-Mu}=\Theta(Mu)$. Thus the orbit
$\psi(\R^2)$ is the image under the continuous map $\Theta$ of the
subgroup $M\R^2+\Z^4$, which is dense since the rows of $M$ are
independent over $\Q$. Hence $\alpha$ satisfies Bochner's condition
(Lemma \ref{BAPlem}(2)), so $\alpha\in\mathcal B(\R^2)$, and
$\Theta(\T^4)=\overline{\psi(\R^2)}=G_\alpha$. The maps
$(z,z^\prime)\mapsto\Theta(z+z^\prime)$ and
$(z,z^\prime)\mapsto\Theta(z)+\Theta(z^\prime)$ are continuous and agree on
the dense set $(M\R^2+\Z^4)^2$, so $\Theta$ is a continuous epimorphism.

\emph{$\Theta$ is injective.} Let $c\in\ker\Theta$. Then
$S_{z-c}=S_z$ for all $z\in\T^4$. By the Proposition of Section~\ref{subsec:genus2},
$S_z$ has a point of multiplicity $2$ at $t$ iff $z+Mt\in Q$. Hence, for
all $z$ and $t$, $z+Mt\in Q$ iff $z-c+Mt\in Q$, that is, $Q=Q+c$. Taking
$z=q_+$ and $z=q_-$ with $t=0$ gives $c\in\{0,q_+-q_-\}\cap\{0,q_--q_+\}$.
Since $q_+-q_-=(1/3,0,0,0)$ and $2(q_+-q_-)\notin\Z^4$, we get $c=0$. A
continuous bijection from a compact space onto a Hausdorff space is a
homeomorphism, so $G_\alpha\cong\T^4$ and $\alpha$ is of toral type $4$.

\medskip\noindent\textbf{(2)} Suppose
$\alpha=\alpha_1+\cdots+\alpha_k$ with $\alpha_j\in\mathcal B_{ud}(\R^2,r)$.

\emph{Step 1: the joint hull.} Equip $\mathcal M(\R^2)^k$ with the extended
metric
\[
 d^k(\beta,\gamma):=\max_j d_H(\beta_j,\gamma_j),
\]
and let $G^\prime$ be the closure of
$\{(u\alpha_1,\dots,u\alpha_k):u\in\R^2\}$. Applying
Bochner's condition to $\alpha_1,\dots,\alpha_k$ in turn shows that every
sequence $u_i$ has a subsequence along which all $u_i\alpha_j$ converge.
As in the proof of Lemma \ref{BAPlem}, $(2)\Rightarrow(4)$, the
pseudometric $d^k(u\cdot,v\cdot)$ on $\R^2$ is totally bounded, and the
proof of Proposition \ref{completion}, Steps 1--2, applies verbatim: $G^\prime$
is a compact metrizable abelian group, and
$\psi^\prime(u):=(u\alpha_1,\dots,u\alpha_k)$ defines a continuous
homomorphism $\psi^\prime:\R^2\to G^\prime$ with dense image. By Lemma \ref{dHlem1},
$G^\prime\subset\mathcal M_{ud}(\R^2,r)^k$.

Concatenating enumerations shows
$d_H(\sum_j\beta_j,\sum_j\gamma_j)\le d^k(\beta,\gamma)$, so
$\pi:G^\prime\to\mathcal M(\R^2)$, $\pi(\beta):=\beta_1+\cdots+\beta_k$, is
continuous. Since $\pi\circ\psi^\prime=\psi$, the density argument used for
$\Theta$ in part (1) shows that $\pi$ is a continuous homomorphism; its image
is compact and contains the dense set $\psi(\R^2)$, so $\pi$ is a continuous
epimorphism $G^\prime\to G_\alpha$.

\emph{Step 2: summand labels are locally constant.} Let
$\beta\in G^\prime$ and $x\in\R^2$ with $\pi(\beta)(x)=1$. Then there is a
unique $j=:\mathrm{lab}(\beta,x)$ with $\beta_j(x)=1$. We claim: if
$\beta^{(i)}\to\beta$ in $G^\prime$, $x_i\to x$ and $\pi(\beta^{(i)})(x_i)=1$,
then $\mathrm{lab}(\beta^{(i)},x_i)=\mathrm{lab}(\beta,x)$ for all large
$i$. Indeed, choose $\eta>0$ with
$\Lambda_{\pi(\beta)}\cap B(x,2\eta)=\{x\}$ and let $i$ be so large that
$d^k(\beta^{(i)},\beta)<\eta$ and $|x_i-x|<\eta$. Then
$d_H(\pi(\beta^{(i)}),\pi(\beta))<\eta$, and a bijection of enumerations
that moves every point by less than $\eta$ maps the points of
$\pi(\beta^{(i)})$ in $B(x,\eta)$, counted with multiplicity, injectively to
points of $\pi(\beta)$ in $B(x,2\eta)$; there is only one such point, of
multiplicity $1$. Hence $x_i$ is the only point of $\pi(\beta^{(i)})$ in
$B(x,\eta)$. With $j:=\mathrm{lab}(\beta,x)$, \eqref{track} applied to
$\beta_j$ and $\beta^{(i)}_j$ gives a point of $\beta^{(i)}_j$ in
$B(x,\eta)$, which must be $x_i$. So
$\mathrm{lab}(\beta^{(i)},x_i)=j$.

\emph{Step 3: a loop around $q_+$.} Identify $\R^2$ with $\C$, let
$x_0:=(1/6,0)$, and for small $\varepsilon>0$ put
$z(s):=(x_0+\varepsilon e^{is},0)\in\T^4$, $s\in[0,2\pi]$. In the notation of the
proof of the Proposition of Section~\ref{subsec:genus2}, the leaf through $z(s)$ has
offset $u(s)=\varepsilon e^{is}$ from $q_+$. By that proof, $G$ is
topologically conjugate to $w\mapsto w^2$ or $w\mapsto\overline w^{\,2}$
near $0$. Hence there are continuous
$t_1,t_2:[0,2\pi]\to\R^2$ such that $t_1(s)\ne t_2(s)$ are the two points of
$S_{z(s)}$ near $0$, both of multiplicity $1$, with $|t_1(s)-t_2(s)|<r$
for $\varepsilon$ small. Moreover, since the loop $u(s)$ winds once around
$0$, the lifts are exchanged: $t_1(2\pi)=t_2(0)$.

We lift this loop to $G^\prime$. Let $e:\R^4\to G_\alpha$,
$e(v):=\Theta(v+\Z^4)$, a continuous homomorphism. We claim that there is a
continuous homomorphism $\lambda:\R^4\to G^\prime$ with $\pi\circ\lambda=e$.
Since $G^\prime$ and $G_\alpha$ are compact abelian groups and $\pi$ is onto,
the dual homomorphism $\widehat\pi:\widehat{G_\alpha}\to\widehat{G^\prime}$ is
injective. The group $\R^4\cong\widehat{\R^4}$ is divisible, hence an
injective $\Z$-module, so the homomorphism
$\widehat e\circ\widehat\pi^{-1}:\widehat\pi(\widehat{G_\alpha})\to\widehat{\R^4}$
extends to a homomorphism $\widehat\lambda:\widehat{G^\prime}\to\widehat{\R^4}$.
Since $\widehat{G^\prime}$ is discrete, $\widehat\lambda$ is continuous, and
its dual $\lambda:\R^4\to G^\prime$ is a continuous homomorphism with
$\widehat{\pi\circ\lambda}=\widehat\lambda\circ\widehat\pi=\widehat e$, so
$\pi\circ\lambda=e$ by Pontryagin--van Kampen duality
\cite{pontryagin,vankampen}; see also \cite{rudin}.
Now put $v(s):=-(x_0+\varepsilon e^{is},0)\in\R^4$ and
$\beta(s):=\lambda(v(s))$. Then $\beta:[0,2\pi]\to G^\prime$ is continuous,
$\beta(2\pi)=\beta(0)$ because $v(2\pi)=v(0)$, and
$\pi(\beta(s))=e(v(s))=\Theta(-z(s))=S_{z(s)}$.

\emph{Step 4: contradiction.} By Step 2 the functions
$s\mapsto\mathrm{lab}(\beta(s),t_i(s))$, $i=1,2$, are locally constant on
the connected interval $[0,2\pi]$, hence constant. Since
$|t_1(0)-t_2(0)|<r$ and every $\beta_j(0)$ lies in $\mathcal M_{ud}(\R^2,r)$,
the two points carry different labels:
$\mathrm{lab}(\beta(0),t_1(0))\ne\mathrm{lab}(\beta(0),t_2(0))$. But
\[
 \mathrm{lab}(\beta(0),t_1(0))=\mathrm{lab}(\beta(2\pi),t_1(2\pi))
 =\mathrm{lab}(\beta(0),t_2(0)),
\]
a contradiction.
\end{proof}

\begin{remark}
The proof of (2) uses only the local monodromy at a point of multiplicity
$2$, the fact that $G_\alpha$ is a torus, and the fact that the joint hull
$G^\prime$ is a compact abelian group. It does not use the toral type of the
summands $\alpha_j$; in particular $G^\prime$ may be infinite-dimensional.
The lift $\lambda$ in Step~3 replaces a local cross-section of $\pi$: for
infinite-dimensional compact groups local cross-sections need not exist in
general, but divisibility of $\R^4$ always provides a homomorphic lift of the
covering map $\R^4\to\T^4\cong G_\alpha$.

Alternatively, a local cross-section of $\pi$ exists. Mostert
(\cite{mostert}, Theorem~3) proved that if $G$ is a locally compact,
separable, metric group of finite dimension and $H$ is a closed subgroup,
then $H$ has a local cross-section in $G$; this does not apply directly,
since $G^\prime$ need not be finite-dimensional. Karube
(\cite{karube}, Theorem~2) extended Mostert's result by eliminating the
hypothesis that $G$ be finite-dimensional in two further cases: a closed
subgroup $H$ of a locally compact group $G$ has a local cross-section if
there are no arbitrarily small nontrivial subgroups in $H$, or if all
sufficiently small subgroups of $G$ lie in $H$. The second case applies
here. Since $G_\alpha\cong\T^4$ is a Lie group, it has a neighbourhood $V$
of $0$ containing no nontrivial subgroup. If $Z$ is a subgroup of
$G^\prime$ contained in $\pi^{-1}(V)$, then $\pi(Z)$ is a subgroup of
$G_\alpha$ contained in $V$, so $\pi(Z)=0$ and $Z\subset\ker\pi$. Hence
$\ker\pi$ has a local cross-section in $G^\prime$.
\end{remark}

\section{Spectral Properties of the Multiset}\label{Section 5}

Throughout this section $A$, $M$, $L$, $\Sigma$, $W$, $h$, $S_z$ and
$\alpha=S_0$ are as in Section~\ref{Section 4}, with $\|A\|L<1$ and the rows
of $M$ linearly independent over $\Q$. We write $k=(k_x,k_y)\in\Z^2\times\Z^2$
for elements of $\Z^4$, put
\[
 \gamma(k):=M^{\mathsf T}k=A^{\mathsf T}k_x+k_y\in\R^2 ,
\]
and use the Fourier conventions
\[
 \widehat f(\xi):=\int_{\R^2}f(t)e^{-2\pi i\xi\cdot t}\,dt,\qquad
 \widehat F(k):=\int_{\T^4}F(z)e^{-2\pi ik\cdot z}\,dz,\qquad
 \widehat\nu(k):=\int_{\T^4}e^{-2\pi ik\cdot z}\,d\nu(z)
\]
for $f\in L^1(\R^2)$, $F\in L^1(\T^4)$ and finite Borel measures $\nu$ on
$\T^4$; $dz$ is Haar measure on $\T^4$ of total mass $1$. Since the rows of
$M$ are independent over $\Q$, the map $k\mapsto\gamma(k)$ is injective, and
its image $M^{\mathsf T}\Z^4$ is a dense subgroup of $\R^2$ of rank $4$. We
identify $w=y_1+iy_2\in\C$ with $(y_1,y_2)\in\R^2$, so that
$k_y\cdot w=k_3y_1+k_4y_2$. We write $x_\pm:=(\pm1/6,0)\in\T^2$ for the
two branch points, so that $q_\pm=(x_\pm,0)$.

\subsection{The transverse coordinate and the measure on \texorpdfstring{$\Sigma$}{Sigma}}

Every $\sigma\in\Sigma$ is a pair $\sigma=(x,y)$ in which $y$ has a unique
representative $w=w(\sigma)\in D_\Lambda$, and $|w|<0.06$. Define
\begin{equation}\label{xprime}
 p^\prime:\Sigma\to\T^2,\qquad p^\prime(\sigma):=x-Aw(\sigma)\bmod\Z^2 .
\end{equation}
This is well defined and continuous because $w(\sigma)$ is a continuous
choice of representative. It is constant along the local plaques of the
foliation: if $|t|$ is small then $\sigma-Mt=(x-At,\,y-t)$, the
representative of $y-t$ is $w-t$, and $(x-At)-A(w-t)=x-Aw$. Thus
$p^\prime(\sigma)$ is the \emph{transverse coordinate} of $\sigma$, and the
leaf $\mathcal L_z$ meets $\Sigma$, near a point $\sigma$, exactly in the
points of the fibre of $p^\prime$ through $\sigma$.

\begin{lemma}\label{pprime}
$p^\prime$ is a branched double cover with branch values $x_\pm$:
$p^{\prime\,-1}(x_\pm)=\{q_\pm\}$, every other fibre consists of exactly two
points, and $p^\prime$ is a local diffeomorphism on
$\Sigma\setminus\{q_+,q_-\}$. In the local chart given by a smooth branch
$W_\pm$ of $W$, its Jacobian determinant is
\begin{equation}\label{Jpprime}
 \det\bigl(I-A\,DW_\pm(x)\bigr)>0 .
\end{equation}
\end{lemma}

\begin{proof}
In the chart $x\mapsto(x,W_\pm(x))$ we have $p^\prime=x-AW_\pm(x)$, with
derivative $I-A\,DW_\pm$. By \eqref{eq:DWbound}, $\|A\,DW_\pm\|\le\|A\|L<1$,
so $\det(I-sA\,DW_\pm)\neq0$ for $s\in[0,1]$, and \eqref{Jpprime} follows by
continuity in $s$. Hence $p^\prime$ is an orientation preserving local
diffeomorphism off $\{q_\pm\}$. The maps $p_s(\sigma):=x-sAw(\sigma)$,
$s\in[0,1]$, give a homotopy from $p=p_0$ to $p^\prime=p_1$, so
$\deg p^\prime=\deg p=2$. By part (2) of the Proposition of
Section~\ref{subsec:genus2} (applied to $sA$, whose proof shows that $q_\pm$
stays an isolated point of its fibre for every $s$), the local degree of
$p^\prime$ at $q_\pm$ is $+2$, and it is $+1$ at every other point. Since
all local degrees are positive and add up to $2$ over each fibre, every
fibre consists either of two points of local degree $1$ or of a single point
of local degree $2$. Since $w(q_\pm)=0$ we have $p^\prime(q_\pm)=x_\pm$, so
$p^{\prime\,-1}(x_\pm)=\{q_\pm\}$.
\end{proof}

\begin{definition}\label{nu}
Let $\nu$ be the Borel measure on $\T^4$, supported by $\Sigma$, defined by
\begin{equation}\label{nudef}
 \int_{\T^4}F\,d\nu
 :=\int_{\T^2}\sum_{\sigma\in p^{\prime\,-1}(x^\prime)}F(\sigma)\,dx^\prime ,
 \qquad F\in C(\T^4).
\end{equation}
\end{definition}

Equivalently, $\nu$ is the restriction to $\Sigma$ of the $2$-form
$\omega:=d(x_1-ay_1-by_2)\wedge d(x_2-cy_1-dy_2)$, which is the contraction
of the volume form $dx_1\wedge dx_2\wedge dy_1\wedge dy_2$ by the two
vector fields $Me_1,Me_2$ spanning the leaves. By \eqref{Jpprime}, in the
base coordinates $x$,
\begin{equation}\label{nubase}
 \int_{\T^4}F\,d\nu
 =\int_{\T^2}\sum_{\pm}F\bigl(x,W_\pm(x)\bigr)\det\bigl(I-A\,DW_\pm(x)\bigr)\,dx ,
\end{equation}
where the integrand is a well-defined function of $x\in\T^2\setminus\{x_\pm\}$,
since the sum is symmetric in the two branches. In particular $\nu$ is a
positive measure, $\nu(\T^4)=2$, and $\operatorname{supp}\nu=\Sigma$,
since its density with respect to area on the smooth part of $\Sigma$ is
positive. The value $\nu(\T^4)=2$ is the density of $\alpha$ computed in
Remark 3 of Section~\ref{subsec:genus2}.

\begin{remark}\label{window}
Let $\Theta:\T^4\to G_\alpha$ be the isomorphism of Theorem~\ref{theorem 2}.
Then the window of Proposition~\ref{completion}(5) is
$\mathcal W=\Theta(\Sigma)$. Indeed $\psi(t)=\Theta(Mt)$, and
$t\in\Lambda_\alpha$ iff $Mt\in\Sigma$, so
$\mathcal W=\Theta\bigl(\overline{\{Mt:t\in\Lambda_\alpha\}}\bigr)\subset\Theta(\Sigma)$.
Conversely let $\sigma\in\Sigma$, so $0\in S_\sigma$. Choose $s_j\in\R^2$ with
$Ms_j\to\sigma$ in $\T^4$. Since $z\mapsto S_z$ is continuous (Lemma~\ref{Scont}),
\eqref{track} gives $t_j\in S_{Ms_j}=\Lambda_\alpha-s_j$ with $t_j\to0$.
Then $s_j+t_j\in\Lambda_\alpha$ and $M(s_j+t_j)\to\sigma$. Thus
$\Theta^{-1}(\mathcal W)=\Sigma$, and $\Theta_*\nu$ is a measure on the window
$\mathcal W$.
\end{remark}

\subsection{The Fourier coefficients of \texorpdfstring{$\nu$}{nu}}

\begin{proposition}\label{nuhat}
For $k=(k_x,k_y)\in\Z^4$,
\begin{equation}\label{nuhatprime}
 \widehat\nu(k)=\int_{\T^2}e^{-2\pi ik_x\cdot x^\prime}\,
 \Phi_{\gamma(k)}(x^\prime)\,dx^\prime,
 \qquad
 \Phi_\gamma(x^\prime):=\sum_{\sigma\in p^{\prime\,-1}(x^\prime)}
 e^{-2\pi i\gamma\cdot w(\sigma)} ,
\end{equation}
that is, $\widehat\nu(k)=\widehat{\Phi_{\gamma(k)}}(k_x)$. In the base
coordinates,
\begin{equation}\label{nuhatbase}
 \begin{split}
 \widehat\nu(k)=\int_{\T^2}e^{-2\pi ik_x\cdot x}
 \Bigl[&\bigl(2+\det A\,\det Dh(x)\bigr)\cos\bigl(2\pi k_y\cdot W(x)\bigr)\\
 &+2i\,\operatorname{tr}\bigl(A\,DW(x)\bigr)\sin\bigl(2\pi k_y\cdot W(x)\bigr)\Bigr]dx ,
 \end{split}
\end{equation}
where $W$ denotes either branch (the integrand does not depend on the
choice). In particular $\widehat\nu(0)=2$ and, for $k_x\in\Z^2$,
\begin{equation}\label{nuhatky0}
 \widehat\nu(k_x,0)=
 \begin{cases}
  2, & k_x=0,\\[2pt]
  \dfrac{i\pi^2\det A}{4096}\,k_1, & k_x=(k_1,k_2)\in\{\pm1\}^2,\\[6pt]
  0, & \text{otherwise.}
 \end{cases}
\end{equation}
\end{proposition}

\begin{proof}
For $\sigma=(x,y)\in\Sigma$ with representative $w$ of $y$, and
$x^\prime=p^\prime(\sigma)$, we have $x=x^\prime+Aw$ modulo $\Z^2$, so
\[
 k\cdot\sigma=k_x\cdot(x^\prime+Aw)+k_y\cdot w
 =k_x\cdot x^\prime+(A^{\mathsf T}k_x+k_y)\cdot w
 =k_x\cdot x^\prime+\gamma(k)\cdot w \pmod 1 .
\]
Substituting $F(z)=e^{-2\pi ik\cdot z}$ in \eqref{nudef} gives
\eqref{nuhatprime}. For \eqref{nuhatbase} substitute the same $F$ in
\eqref{nubase}. Fix a point $x\ne x_\pm$ and a branch, and put
$\theta:=2\pi k_y\cdot W_+(x)$, $B:=A\,DW_+(x)$. Since $W_-=-W_+$, the two
terms of the sum are $e^{-i\theta}\det(I-B)$ and $e^{i\theta}\det(I+B)$. For
a $2\times2$ matrix $B$, $\det(I\mp B)=1\mp\operatorname{tr}B+\det B$, so
the sum equals
\[
 2(1+\det B)\cos\theta+2i\operatorname{tr}B\,\sin\theta .
\]
Both terms are even under $W_+\mapsto-W_+$, so they do not depend on the
branch. Finally $\det B=\det A\,\det DW_+$, and $W_+=V\circ h$ where $V$ is
a branch of $re^{i\phi}\mapsto re^{i\phi/2}$; in polar coordinates $V$ is
$(r,\phi)\mapsto(r,\phi/2)$, which preserves orientation and halves area, so
$\det DV=1/2$ and $\det DW_+=\tfrac12\det Dh$. This gives \eqref{nuhatbase}.

For $k_y=0$ the integrand of \eqref{nuhatbase} is $2+\det A\det Dh(x)$.
From the Jacobian of $g$ computed in Section~\ref{subsec:genus2},
$\det Dg(x)=-4\pi^2\sin(2\pi x_1)\cos(2\pi x_2)$, and $h=g/64$, so
\[
 2+\det A\,\det Dh(x)=2-\frac{\pi^2\det A}{1024}\,\sin(2\pi x_1)\cos(2\pi x_2).
\]
The Fourier coefficient of $\sin(2\pi x_1)\cos(2\pi x_2)$ at
$(k_1,k_2)\in\{\pm1\}^2$ is $\frac{k_1}{2i}\cdot\frac12=-\frac{ik_1}{4}$, and
all its other coefficients vanish. This gives \eqref{nuhatky0}.
\end{proof}

\begin{proposition}\label{generate}
The set $\{k\in\Z^4:\widehat\nu(k)\ne0\}$ generates $\Z^4$ as a group.
\end{proposition}

\begin{proof}
Let $\Gamma$ be the subgroup it generates and suppose $\Gamma\ne\Z^4$. Its
annihilator $\Gamma^\perp:=\{c\in\T^4:e^{2\pi ik\cdot c}=1\ \forall k\in\Gamma\}$
is then a nontrivial closed subgroup of $\T^4$ (finite if $\Gamma$ has finite
index, and containing a circle otherwise). Let $c\in\Gamma^\perp$, $c\ne0$,
and let $\nu_c$ be the translate $\nu_c(F):=\nu(F(\cdot+c))$. Then
$\widehat{\nu_c}(k)=e^{-2\pi ik\cdot c}\,\widehat\nu(k)=\widehat\nu(k)$ for every
$k$, so $\nu_c=\nu$, and $\Sigma+c=\operatorname{supp}\nu_c=\Sigma$. A
translation of $\T^4$ is a diffeomorphism, so it maps the two points $q_\pm$
at which $\Sigma$ is not a $C^1$ submanifold (its tangent cone there,
described in Section~\ref{subsec:genus2}, is not a plane) onto themselves:
$Q+c=Q$ with $Q=\{q_+,q_-\}$. As in the proof of Theorem~\ref{theorem 2}(1)
this forces $c\in\{0,q_+-q_-\}\cap\{0,q_--q_+\}=\{0\}$, a contradiction.
\end{proof}

\subsection{The Fourier--Bohr coefficients and the spectrum of \texorpdfstring{$\mu_\alpha$}{mu-alpha}}

For $g\in C_c(\R^2)$ define
\begin{equation}\label{Phig}
 \Phi^g:\T^4\to\C,\qquad \Phi^g(z):=\sum_{t\in S_z}g(t),
\end{equation}
where the points of $S_z$ are counted with multiplicity. By
Lemma~\ref{Scont}, $z\mapsto S_z$ is continuous into
$(\mathcal M(\R^2),d_H)$, so $\Phi^g\in C(\T^4)$; and since
$S_{z+Ms}=S_z-s$,
\begin{equation}\label{fconvmu}
 (f*\mu_\alpha)(\tau)=\sum_{t\in S_0}f(\tau-t)=\Phi^{\check f}(M\tau),
 \qquad \check f(t):=f(-t),
\end{equation}
for $f\in C_c(\R^2)$ and $\tau\in\R^2$.

\begin{theorem}\label{Poisson}
\begin{enumerate}
\item For $g\in C_c(\R^2)$ and $k\in\Z^4$,
\begin{equation}\label{Phighat}
 \widehat{\Phi^g}(k)=\widehat\nu(k)\,\widehat g\bigl(-\gamma(k)\bigr).
\end{equation}
\item For $f\in C_c(\R^2)$ the BAP function $f*\mu_\alpha$ has
Fourier--Bohr coefficients
\[
 \lim_{R\to\infty}\frac1{|B(0,R)|}\int_{B(0,R)}(f*\mu_\alpha)(\tau)
 e^{-2\pi i\xi\cdot\tau}\,d\tau
 =\begin{cases}\widehat f(\xi)\,\widehat\nu(k), & \xi=\gamma(k),\ k\in\Z^4,\\
 0, & \xi\notin M^{\mathsf T}\Z^4 .\end{cases}
\]
Consequently the Fourier--Bohr coefficients of $\mu_\alpha$ are
$c_{\gamma(k)}(\mu_\alpha)=\widehat\nu(k)$ and $c_\xi(\mu_\alpha)=0$ for
$\xi\notin M^{\mathsf T}\Z^4$. The Bohr spectrum of $\alpha$ is
\[
 \operatorname{Spec}(\alpha)=\{\gamma(k):k\in\Z^4,\ \widehat\nu(k)\neq0\},
\]
it generates the group $M^{\mathsf T}\Z^4\cong\Z^4$, and the density of
$\alpha$ is $c_0(\mu_\alpha)=\widehat\nu(0)=2$. If $\det A\ne0$, then
$\operatorname{Spec}(\alpha)$ contains the four points $A^{\mathsf T}(\pm1,\pm1)$.
\end{enumerate}
\end{theorem}

\begin{proof}
(1) Consider the map
\[
 \Psi:\Sigma\times\R^2\to\T^4,\qquad \Psi(\sigma,t):=\sigma-Mt .
\]
For $z\in\T^4$, $\Psi(\sigma,t)=z$ iff $\sigma=z+Mt\in\Sigma$, that is,
iff $t\in S_z$ and $\sigma=z+Mt$. So the fibre $\Psi^{-1}(z)$ is in bijection
with the points of $S_z$; off the null set $Q-M\R^2$ of $z$ for which $S_z$
has a double point, the multiplicities are all $1$. Near a point
$(\sigma_0,t_0)$ with $\sigma_0\ne q_\pm$ use the coordinates $(x^\prime,t)$,
where $x^\prime=p^\prime(\sigma)$ and $\sigma=(x^\prime+Aw(x^\prime),w(x^\prime))$
for a local smooth inverse of $p^\prime$. Then, with $s:=w(x^\prime)-t$,
\[
 \Psi(\sigma,t)=\bigl(x^\prime+As,\ s\bigr)\bmod\Z^4 .
\]
The map $(x^\prime,t)\mapsto(x^\prime,s)$ has Jacobian determinant $\pm1$,
and $(x^\prime,s)\mapsto(x^\prime+As,s)$ is linear with determinant $1$. Hence
$\Psi$ is a local diffeomorphism that carries the measure
$\nu\otimes dt$ (which is $dx^\prime\,dt$ in these coordinates, by
\eqref{nudef}) to Lebesgue measure. Since $\{q_\pm\}\times\R^2$ is
$\nu\otimes dt$-null, for every bounded Borel $G$ on $\Sigma\times\R^2$ with
support in $\Sigma\times K$, $K$ compact,
\[
 \int_{\T^4}\sum_{(\sigma,t)\in\Psi^{-1}(z)}G(\sigma,t)\,dz
 =\int_{\R^2}\int_{\T^4}G(\sigma,t)\,d\nu(\sigma)\,dt .
\]
Take $G(\sigma,t):=g(t)e^{-2\pi ik\cdot(\sigma-Mt)}$. The left side is
$\int\Phi^g(z)e^{-2\pi ik\cdot z}dz=\widehat{\Phi^g}(k)$, and since
$k\cdot Mt=\gamma(k)\cdot t$, the right side is
\[
 \int_{\R^2}g(t)e^{2\pi i\gamma(k)\cdot t}\,dt\int_{\T^4}e^{-2\pi ik\cdot\sigma}\,d\nu(\sigma)
 =\widehat g\bigl(-\gamma(k)\bigr)\,\widehat\nu(k).
\]

(2) Let $\Phi:=\Phi^{\check f}$, so that $(f*\mu_\alpha)(\tau)=\Phi(M\tau)$
by \eqref{fconvmu}; this uses $S_{Ms}=S_0-s$. If $\Phi$ is a trigonometric
polynomial $\sum_kb_ke^{2\pi ik\cdot z}$, then
$\Phi(M\tau)=\sum_kb_ke^{2\pi i\gamma(k)\cdot\tau}$, and since
$k\mapsto\gamma(k)$ is injective, the mean of
$\Phi(M\tau)e^{-2\pi i\xi\cdot\tau}$ equals $b_k$ if $\xi=\gamma(k)$ and $0$
if $\xi\notin M^{\mathsf T}\Z^4$. Approximating $\Phi$ uniformly by Fej\'er
means, which changes the Fourier coefficients and the means by at most the
uniform error, gives the same formula for every $\Phi\in C(\T^4)$, with
$b_k=\widehat\Phi(k)$. By \eqref{Phighat} with $g=\check f$,
$\widehat\Phi(k)=\widehat\nu(k)\,\widehat{\check f}(-\gamma(k))
=\widehat\nu(k)\,\widehat f(\gamma(k))$, which is the stated formula. Since
$c_\xi(f*\mu_\alpha)=\widehat f(\xi)c_\xi(\mu_\alpha)$ and for every $\xi$
there is $f\in C_c(\R^2)$ with $\widehat f(\xi)\ne0$, the coefficients of
$\mu_\alpha$ are as stated. The generation statement is
Proposition~\ref{generate}, and the last two statements follow from
\eqref{nuhatky0} and $\gamma(k_x,0)=A^{\mathsf T}k_x$.
\end{proof}

\subsection{Decay of \texorpdfstring{$\midhat{\nu}$}{nu-hat} and local summability}
The spectrum generates the dense group $M^{\mathsf T}\Z^4$, and it is not
locally finite (Theorem~\ref{notcrystalline} below). So the Fourier transform
of $\mu_\alpha$ can be a measure only if the coefficients are summable over
every bounded set of frequencies. We show that this is the case. The key point is
that $\Phi_\gamma$ in \eqref{nuhatprime} is smooth except for conical
singularities at the two branch values.

\begin{lemma}\label{decay}
Let $P\subset\T^2$ be finite and let $f\in C(\T^2)$ be $C^3$ on
$\T^2\setminus P$ with
\[
 |\partial^\beta f(x)|\le K\,\operatorname{dist}(x,P)^{1-|\beta|}
 \qquad(x\notin P,\ 1\le|\beta|\le3).
\]
Then there is a constant $C$, depending only on $P$, such that
\[
 |\widehat f(k)|\le C\,(K+\|f\|_\infty)\,|k|^{-3}\log(2+|k|)
 \qquad(k\in\Z^2\setminus\{0\}).
\]
\end{lemma}

\begin{proof}
Let $4\delta_0$ be the minimum of $1/2$ and the distances between distinct
points of $P$. Fix $\eta\in C^\infty(\R^2)$ with $\eta=1$ on $B(0,\delta_0)$
and support in $B(0,2\delta_0)$, put $\eta_p(x):=\eta(x-p)$ (periodized),
and $f_0:=f-\sum_{p\in P}f(p)\eta_p$. The coefficients of the smooth
functions $\eta_p$ decay faster than any power of $|k|$, so it suffices to
prove the estimate for $f_0$, which satisfies the same derivative bounds with
$K$ replaced by $C(K+\|f\|_\infty)$, and in addition $f_0(p)=0$, so
$|f_0(x)|\le K\operatorname{dist}(x,p)$ near $p$.

Let $|k|\ge1/\delta_0$, put $\delta:=1/|k|$, and fix $\chi\in C_c^\infty(\R^2)$
with $\chi=1$ on $B(0,1)$ and support in $B(0,2)$. Let
$\chi_p(x):=\chi((x-p)/\delta)$ and split
$f_0=\sum_pf_0\chi_p+f_0\bigl(1-\sum_p\chi_p\bigr)$. First,
$\bigl|\int f_0\chi_pe^{-2\pi ik\cdot x}dx\bigr|\le\int_{|x-p|<2\delta}K|x-p|\,dx\le CK\delta^3$.
Second, $f_1:=f_0(1-\sum_p\chi_p)$ is $C^3$ on $\T^2$, so integrating by
parts three times in the direction $e:=k/|k|$,
\[
 \Bigl|\int f_1e^{-2\pi ik\cdot x}dx\Bigr|
 \le(2\pi|k|)^{-3}\int_{\T^2}|(e\cdot\nabla)^3f_1|\,dx .
\]
By Leibniz's rule $(e\cdot\nabla)^3f_1$ is a sum of products of derivatives
of order $j$ of $f_0$ and of order $3-j$ of $1-\sum\chi_p$. The term $j=3$
is bounded by $CK\operatorname{dist}(x,P)^{-2}$ on
$\{\operatorname{dist}(x,P)\ge\delta\}$, whose integral is at most
$CK(1+\log(1/\delta))$. The terms with $j<3$ are supported in the annuli
$\delta\le|x-p|\le2\delta$, of area $C\delta^2$, where they are bounded by
$CK\delta^{1-j}\delta^{j-3}=CK\delta^{-2}$; so they contribute at most $CK$.
Hence $|\widehat{f_0}(k)|\le CK|k|^{-3}\log(2+|k|)$. The finitely many $k$
with $|k|<1/\delta_0$ are covered by $|\widehat f_0(k)|\le\|f_0\|_\infty$.
\end{proof}

\begin{proposition}\label{nudecay}
There is a constant $C$ such that for all $k=(k_x,k_y)\in\Z^4$
\[
 |\widehat\nu(k)|\le C\,\bigl(1+|\gamma(k)|\bigr)^3\,(1+|k_x|)^{-3}\log(2+|k_x|).
\]
\end{proposition}

\begin{proof}
By \eqref{nuhatprime} and Lemma \ref{decay} with $P=\{x_+,x_-\}$, it
suffices to show that $\|\Phi_\gamma\|_\infty\le2$ and that $\Phi_\gamma$
satisfies the hypothesis of Lemma \ref{decay} with $K\le C(1+|\gamma|)^3$.
Away from $P$, Lemma \ref{pprime} shows that $\Phi_\gamma$ is a sum of two
terms $e^{-2\pi i\gamma\cdot w_j(x^\prime)}$ with $w_j$ smooth, with
derivatives up to order $3$ bounded on compact subsets of
$\T^2\setminus P$, and the chain rule gives derivative bounds
$C(1+|\gamma|)^3$ there.

Near $x_0\in P$ write $x^\prime=x_0+u$ and use the notation of the proof of
the Proposition of Section~\ref{subsec:genus2}: in the coordinate $w$ on
$\Sigma$ near $(x_0,0)$ we have $p^\prime=x_0+G(w)$ with
$G(w)=h^{-1}(Q(w))-x_0-Aw$ and $Q(w)=w^2/|w|$. The function $Q$ is smooth
off $0$ and positively homogeneous of degree $1$, so
$|\partial^\beta Q(w)|\le C|w|^{1-|\beta|}$. Since $h^{-1}$ is smooth near
$0$, the chain rule gives $|\partial^\beta G(w)|\le C|w|^{1-|\beta|}$ for
$1\le|\beta|\le3$ and $0<|w|<\rho$. By that proof, $G$ is a local
diffeomorphism on the punctured disc with
$\|DG(w)^{-1}\|\le(1/L-\|A\|)^{-1}$, and $|G(w)|\asymp|w|$. On any sector
of a small punctured disc around $u=0$ the two solutions $w_1(u),w_2(u)$ of
$G(w)=u$ are smooth, $|w_j(u)|\asymp|u|$, and differentiating
$G(w_j(u))=u$ up to three times gives
$|\partial^\beta w_j(u)|\le C|u|^{1-|\beta|}$ for $1\le|\beta|\le3$. By the
chain rule each derivative of order $|\beta|$ of $e^{-2\pi i\gamma\cdot w_j(u)}$
is a sum of terms $\gamma^m$ times products of $m$ derivatives of $w_j$ of
total order $|\beta|$, hence bounded by
$C(1+|\gamma|)^{|\beta|}|u|^{m-|\beta|}\le C(1+|\gamma|)^3|u|^{1-|\beta|}$.
The sum $\Phi_\gamma(x_0+u)=\sum_je^{-2\pi i\gamma\cdot w_j(u)}$ does not
depend on the labelling of the two solutions, so these bounds hold on the
whole punctured disc.
\end{proof}

\begin{remark}
The singularity of $\Phi_\gamma$ at a branch value is genuinely conical. If
$A=0$, then $w_2=-w_1$ and $\Phi_\gamma=2\cos(2\pi\gamma\cdot w_1)$, whose
leading singular term $-4\pi^2(\gamma\cdot w_1)^2$ is positively homogeneous
of degree $2$ in $u$ but not smooth; this suggests the decay $|k_x|^{-4}$.
For $A\ne0$ the leading term of $w_1+w_2$ is positively homogeneous of
degree $1$ and not linear (Lemma~\ref{nonlinear} below), and then $|k_x|^{-3}$ is the expected
order of decay, up to the logarithm.
\end{remark}

\begin{theorem}\label{FTmu}
The series
\begin{equation}\label{muhat}
 \widehat{\mu_\alpha}=\sum_{k\in\Z^4}\widehat\nu(k)\,\delta_{\gamma(k)}
\end{equation}
converges absolutely on every bounded subset of $\R^2$ (local summability):
there is $C$ such that for every $\xi\in\R^2$
\begin{equation}\label{locsum}
 \sum_{k:\ |\gamma(k)-\xi|\le1}|\widehat\nu(k)|\le C(1+|\xi|)^3 .
\end{equation}
Thus \eqref{muhat} defines a pure point, tempered complex measure, and it
is the Fourier transform of $\mu_\alpha$ in $\mathcal S^\prime(\R^2)$.
Equivalently, the generalized Poisson summation formula
\begin{equation}\label{poisson}
 \sum_{t\in\Lambda_\alpha}\alpha(t)\,\widehat f(t)
 =\sum_{k\in\Z^4}\widehat\nu(k)\,f\bigl(\gamma(k)\bigr)
\end{equation}
holds for every $f\in\mathcal S(\R^2)$, with both sides absolutely
convergent. The set of atoms of $\widehat{\mu_\alpha}$ is
$\operatorname{Spec}(\alpha)\subset M^{\mathsf T}\Z^4$.
\end{theorem}

\begin{proof}
If $|\gamma(k)-\xi|\le1$, then $k_y\in\Z^2$ lies in the closed unit disc
around $\xi-A^{\mathsf T}k_x$, so for each $k_x$ there are at most $9$
such $k$. By Proposition \ref{nudecay},
\[
 \sum_{|\gamma(k)-\xi|\le1}|\widehat\nu(k)|
 \le 9C(2+|\xi|)^3\sum_{k_x\in\Z^2}(1+|k_x|)^{-3}\log(2+|k_x|),
\]
and the last series converges. This proves \eqref{locsum}, so \eqref{muhat}
is a measure $\rho$ with $|\rho|(B(\xi,1))\le C(1+|\xi|)^3$; in particular
$\rho$ is tempered.

For \eqref{poisson} let $f\in\mathcal S(\R^2)$ and first assume, in
addition, that $g:=\widehat f$ has compact support. The Fourier series of
$\Phi^g$ converges absolutely: by \eqref{Phighat},
$\widehat{\Phi^g}(k)=\widehat\nu(k)\widehat g(-\gamma(k))=\widehat\nu(k)f(\gamma(k))$
by Fourier inversion, and
\[
 \sum_k|\widehat\nu(k)f(\gamma(k))|
 \le\sum_{\ell\in\Z^2}\ \sup_{|\xi-\ell|\le1}|f(\xi)|
 \sum_{|\gamma(k)-\ell|\le1}|\widehat\nu(k)|
 \le C\sum_{\ell\in\Z^2}(1+|\ell|)^3\sup_{|\xi-\ell|\le1}|f(\xi)|<\infty .
\]
Since $\Phi^g$ is continuous, its absolutely convergent Fourier series
converges to it everywhere, and at $z=0$ this is \eqref{poisson}. For general
$f\in\mathcal S(\R^2)$ choose $\phi\in C_c^\infty(\R^2)$ with $\phi(0)=1$, put
$\phi_\varepsilon(t):=\phi(\varepsilon t)$, and let $f_\varepsilon$ be the
Schwartz function with $\widehat{f_\varepsilon}=\phi_\varepsilon\widehat f$,
that is, $f_\varepsilon=f*\varepsilon^{-2}\check\phi(\cdot/\varepsilon)$
with $\check\phi$ the inverse Fourier transform of $\phi$. As
$\varepsilon\to0$, the left side of \eqref{poisson} for $f_\varepsilon$
converges to that for $f$ by dominated convergence, since $\mu_\alpha$ is
translation bounded (the number of points of $\alpha$ in a unit ball is
bounded by $\sup_z\Phi^g(z)$ for a suitable bump $g$). The functions
$f_\varepsilon$ converge to $f$ in $\mathcal S(\R^2)$, so
$\sup_\xi(1+|\xi|)^6|f_\varepsilon(\xi)-f(\xi)|\to0$, and by \eqref{locsum}
the right side converges too. This proves \eqref{poisson} for every
$f\in\mathcal S(\R^2)$. The left side of \eqref{poisson} is
$\langle\mu_\alpha,\widehat f\rangle=\langle\widehat{\mu_\alpha},f\rangle$ and
the right side is $\langle\rho,f\rangle$, so $\widehat{\mu_\alpha}=\rho$.
\end{proof}

\subsection{The multiset is not crystalline}\label{subsec:notcrystalline}

A tempered measure is called \emph{crystalline} if it and its Fourier
transform are pure point measures with locally finite supports
\cite{alon}. Since $\operatorname{Spec}(\alpha)$ is the set of atoms of
$\widehat{\mu_\alpha}$, the measure $\mu_\alpha$ is crystalline iff
$\operatorname{Spec}(\alpha)$ is locally finite. That
$\operatorname{Spec}(\alpha)$ generates a dense group does not exclude this.
We exclude it by means of the conical singularities of $\Sigma$.

We use the notation of the proof of the Proposition of
Section~\ref{subsec:genus2}. Let $x_0\in\{x_+,x_-\}$, $H:=Dh(x_0)$ and
$G_0(w)=H^{-1}Q(w)-Aw$, where $Q(w)=w^2/|w|$ and $Q(0)=0$. By that proof
$G_0$ is positively homogeneous of degree $1$, vanishes only at $0$, has
winding number $\pm2$ around $0$, and is a local diffeomorphism off $0$ whose
Jacobian determinant has constant sign. Hence for $u\ne0$ the equation
$G_0(w)=u$ has exactly two solutions $\omega_1(u),\omega_2(u)$. Put
\[
 s(u):=\omega_1(u)+\omega_2(u)\quad(u\ne0),\qquad s(0):=0 .
\]
The function $s$ does not depend on the labelling of the solutions, it is
positively homogeneous of degree $1$, and it is smooth off $0$.

\begin{lemma}\label{nonlinear}
The function $s:\R^2\to\R^2$ is not linear.
\end{lemma}

\begin{proof}
Put $K:=HA$. Then $\|K\|\le L\|A\|<1$, and $G_0(w)=u$ iff
\begin{equation}\label{QK}
 Q(w)-Kw=U,\qquad U:=Hu .
\end{equation}
Since the rows of $M$ are independent over $\Q$, $A\ne0$, and so $K\neq0$.
Suppose that $s$ is linear. Then the sum of the two solutions of \eqref{QK}
is $TU$, where $T:=sH^{-1}$ is linear. We show that $K=0$, a contradiction.

\emph{Normalization.} The function $v\mapsto\operatorname{Im}(\overline{v}^{\,2}Kv)$
on the circle $|v|=1$ is continuous and odd, so it vanishes at some $v$, and
then $Kv=kv^2$ with $k\in\R$. Replacing $v$ by $-v$ if necessary we have
$0\le k<1$. Since $Q(vw)=v^2Q(w)$, substituting $vw$ for $w$ and $v^2U$
for $U$ in \eqref{QK} replaces $K$ by $w\mapsto v^{-2}K(vw)$ and $T$ by
$U\mapsto v^{-1}T(v^2U)$. So we may assume that $v=1$, that is, $K1=k$.

\emph{The solutions for $U_0:=1-k^2$.} They are $1+k$ and $-(1-k)$, since
$(1+k)-k(1+k)=U_0$ and $(1-k)+k(1-k)=U_0$. Hence $TU_0=2k$. At a
point $r>0$ of the real axis $DQ(r)=J:=\operatorname{diag}(1,2)$, and
$DQ(-r)=-J$ because $Q$ is even. Differentiating \eqref{QK} at the two
solutions gives
\begin{equation}\label{Tformula}
 T=(J-K)^{-1}-(J+K)^{-1} .
\end{equation}

\emph{The solutions for $-U_0$.} Their sum is $-TU_0=-2k$, so they are
$-k+d$ and $-k-d$ with $d=x+iy\neq0$. Put $m:=k+d$ and $n:=k-d$. Since $Q$ is
even, adding and subtracting the two equations \eqref{QK} gives
\begin{equation}\label{addsub}
 Q(m)+Q(n)=-2U_0-2k\,K1=-2,\qquad Q(n)-Q(m)=2Kd .
\end{equation}
If $y=0$, then $Q(m),Q(n)\ge0$, which contradicts the first equation. So
$y\ne0$. Since $\operatorname{Im}Q(a+ib)=2ab/|a+ib|$, the imaginary part
of the first equation gives
\[
 \frac{k+x}{\sqrt{(k+x)^2+y^2}}=\frac{k-x}{\sqrt{(k-x)^2+y^2}} .
\]
The function $a\mapsto a/\sqrt{a^2+y^2}$ is strictly increasing, so $x=0$. Thus
$d=iy$, $m=k+iy$ and $n=\overline m$, and the second equation in
\eqref{addsub} becomes $-4iky/|m|=2y\,Ki$, that is,
\begin{equation}\label{bvalue}
 Ki=ib,\qquad b:=-\frac{2k}{\sqrt{k^2+y^2}} .
\end{equation}
Hence $K=\operatorname{diag}(k,b)$, $|b|\le\|K\|<1$, and \eqref{Tformula} gives
\begin{equation}\label{Ti}
 Ti=i\Bigl(\frac1{2-b}-\frac1{2+b}\Bigr)=\frac{2b}{4-b^2}\,i .
\end{equation}

\emph{Comparison at $-U_0$.} Let $w(\varepsilon)$ be the smooth solution of
\eqref{QK} for $U=-U_0+i\varepsilon$ with $w(0)=w_0:=-k+iy$, and put
$\eta=\eta_1+i\eta_2:=w^\prime(0)$. Since $K$ and $Q$ commute with complex
conjugation, the other solution is $\overline{w(-\varepsilon)}$. The sum of
the two solutions has derivative $\eta-\overline\eta=2i\eta_2$ at
$\varepsilon=0$, so $Ti=2i\eta_2$. On the other hand $|Q(w)|=|w|$, so
$|w(\varepsilon)|^2=|-U_0+i\varepsilon+Kw(\varepsilon)|^2$. At
$\varepsilon=0$ the number inside the absolute value on the right is
$-(1-k^2)-k^2+iby=-1+iby$, and its derivative is $k\eta_1+i(1+b\eta_2)$.
Differentiating both sides at $\varepsilon=0$ and dividing by $2$ gives
\[
 -k\eta_1+y\eta_2=-k\eta_1+by(1+b\eta_2),
\]
so $\eta_2=b/(1-b^2)$. Comparing with \eqref{Ti} we obtain
\[
 \frac{b}{1-b^2}=\frac{b}{4-b^2},
\]
hence $b=0$. Then $k=0$ by \eqref{bvalue}, and $K=0$.
\end{proof}

\begin{theorem}\label{notcrystalline}
$\operatorname{Spec}(\alpha)$ is not locally finite. Consequently
$\mu_\alpha$ is not a crystalline measure.
\end{theorem}

\begin{proof}
Suppose that $\operatorname{Spec}(\alpha)$ is locally finite.

\emph{Step 1: $\Phi^g$ is a trigonometric polynomial if $\widehat g$ has
compact support.} Let $g\in\mathcal S(\R^2)$ with
$\widehat g\in C_c^\infty(\R^2)$, and define $\Phi^g$ by \eqref{Phig}. The
number of points of $S_z$ in a unit ball is bounded uniformly in $z$ and in
the ball. Hence, if $\phi\in C_c^\infty(\R^2)$ with $\phi(0)=1$ and
$g_\varepsilon(t):=\phi(\varepsilon t)g(t)$, then
$\Phi^{g_\varepsilon}\to\Phi^g$ uniformly on $\T^4$ as $\varepsilon\to0$,
and $\widehat{g_\varepsilon}\to\widehat g$ uniformly. So
$\Phi^g\in C(\T^4)$ and \eqref{Phighat} holds for $g$:
$\widehat{\Phi^g}(k)=\widehat\nu(k)\widehat g(-\gamma(k))$. If this is not
$0$, then $\gamma(k)$ lies in $\operatorname{Spec}(\alpha)$ and in the compact set
$-\operatorname{supp}\widehat g$. Since $\operatorname{Spec}(\alpha)$ is
locally finite and $\gamma$ is injective, there are only finitely many such $k$.
A continuous function on $\T^4$ with finitely many nonzero Fourier
coefficients is a trigonometric polynomial, so $\Phi^g\in C^\infty(\T^4)$.

\emph{Step 2: a formula for $\Phi^g(x,0)$.} For $x^\prime\in\T^2$ let
$w_1(x^\prime),w_2(x^\prime)$ be the values of $w(\sigma)$ at the two points
$\sigma$ of $p^{\prime\,-1}(x^\prime)$, with $w_1=w_2=0$ if
$x^\prime=x_\pm$. Let $x\in\T^2$, and write $t\in\R^2$ as $t=n+w$ with
$n\in\Z^2$ and $w\in D_\Lambda$. Then $(x,0)+Mt\in\Sigma$ iff
$\sigma:=(x+At,t)\bmod\Z^4$ lies on $\Sigma$, and in that case $w=w(\sigma)$ and
$p^\prime(\sigma)=x+An$. Hence
\begin{equation}\label{Psin}
 \Phi^g(x,0)=\sum_{n\in\Z^2}\Psi_n(x+An),\qquad
 \Psi_n(x^\prime):=g\bigl(n+w_1(x^\prime)\bigr)+g\bigl(n+w_2(x^\prime)\bigr).
\end{equation}

\emph{Step 3: one-sided derivatives.} Locally on $\T^2\setminus\{x_\pm\}$ the
functions $w_j$ can be chosen smooth, and differentiating
$w_j=W(x^\prime+Aw_j)$, where $W$ is a smooth branch, gives
$Dw_j=(I-DW\,A)^{-1}DW$, so $\|Dw_j\|\le C:=L/(1-\|A\|L)$. Since $w_1$
and $w_2$ tend to $0$ at $x_\pm$, they can be chosen on every segment as
continuous functions with Lipschitz constant $C$. Since $|w_j|<0.06$,
it follows that for $u\in\R^2$ and $r>0$
\[
 |\Psi_n(x^\prime+ru)-\Psi_n(x^\prime)|
 \le2C\,r|u|\sup_{|t-n|\le1}|\nabla g(t)| ,
\]
and the sum of the right-hand sides over $n\in\Z^2$ is finite. By
dominated convergence the one-sided derivative
\[
 D(u):=\lim_{r\downarrow0}\frac{\Phi^g(x_++ru,0)-\Phi^g(x_+,0)}r
\]
can be computed term by term in \eqref{Psin}, provided that the limit of each
term exists. If $x_++An\ne x_\pm$ in $\T^2$, then $\Psi_n$ is smooth near
$x_++An$, and the limit is a linear function of $u$.

Now let $x_++An=x_0\in\{x_+,x_-\}$. For small $u\ne0$ and $0<r\le1$ the values
$w_1(x_0+ru),w_2(x_0+ru)$ are the two solutions of $G(w)=ru$, where
$G(w)=h^{-1}(Q(w))-x_0-Aw$. As $r\to0$, the functions $G_r(w):=r^{-1}G(rw)$
converge to $G_0$, together with their first derivatives, uniformly on compact
subsets of $\R^2\setminus\{0\}$. Since $DG_0$ is invertible off $0$, the
implicit function theorem gives, for small $r$, solutions of $G_r(w)=u$ near
$\omega_1(u)$ and near $\omega_2(u)$, and these are all the solutions. So, up
to the labelling,
\[
 w_j(x_0+ru)=r\,\omega_j(u)+o(r)\qquad(r\downarrow0),
\]
and by homogeneity this holds for every $u$. The limit of the $n$-th term is
therefore $\nabla g(n)\cdot s_{x_0}(u)$, where $s_{x_0}$ is the function $s$ of Lemma
\ref{nonlinear} for the branch point $x_0$. With
$N_\pm:=\{n\in\Z^2:x_++An=x_\pm\text{ in }\T^2\}$ we conclude that
\[
 D(u)=\ell(u)+E_g(u),\qquad
 E_g(u):=\sum_{n\in N_+}\nabla g(n)\cdot s_{x_+}(u)
 +\sum_{n\in N_-}\nabla g(n)\cdot s_{x_-}(u),
\]
where $\ell$ is linear.

\emph{Step 4: contradiction.} By Step 1, $D$ is linear, so $E_g$ is linear
whenever $\widehat g\in C_c^\infty(\R^2)$. Such $g$ are dense in
$\mathcal S(\R^2)$, for fixed $u$ the map $g\mapsto E_g(u)$ is continuous on
$\mathcal S(\R^2)$, and a pointwise limit of linear functions is linear. So
$E_g$ is linear for every $g\in\mathcal S(\R^2)$. Let $e\in\R^2$, and choose
$g\in C_c^\infty(\R^2)$ with support in $B(0,1/2)$ and $g(t)=e\cdot t$ near
$0$. Since $0\in N_+$ and $0\notin N_-$, we get $E_g(u)=e\cdot s_{x_+}(u)$. As
$e$ is arbitrary, $s_{x_+}$ is linear, which contradicts Lemma
\ref{nonlinear}.
\end{proof}

\subsection{A numerical illustration}\label{subsec:numerics}

We take
\[
 A=\begin{pmatrix}\sqrt2-1&\sqrt3-1\\ \sqrt5-2&\sqrt7-2\end{pmatrix},
 \qquad \|A\|<1.09,\qquad \det A\approx0.0947 .
\]
Then $\|A\|L<0.16<1$, and the rows of $M$ are linearly independent over $\Q$.
Indeed, let $k\in\Z^4$ with $M^{\mathsf T}k=0$. The first coordinate gives
$k_1(\sqrt2-1)+k_2(\sqrt5-2)+k_3=0$, so $k_1=k_2=k_3=0$, because
$1,\sqrt2,\sqrt5$ are linearly independent over $\Q$. The second coordinate
then gives $k_4=0$.

\begin{figure}[ht]
\centering
\includegraphics[width=\textwidth]{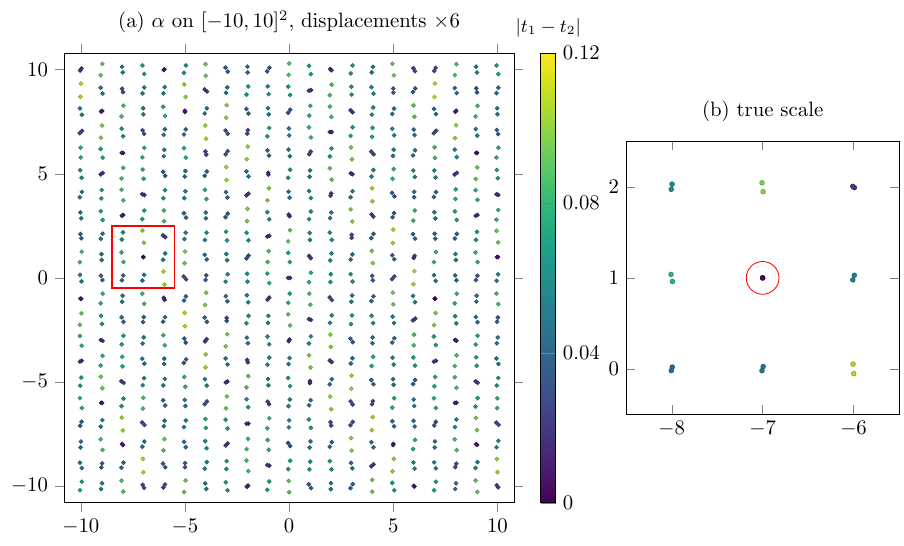}
\caption{The multiset $\alpha=S_0$ for the matrix $A$ of
Section~\ref{subsec:numerics}. (a) The $441$ pairs of points carried by the lattice points in
$[-10,10]^2$; the displacements from the lattice points are magnified
$6$ times, and the colour gives the distance between the two points of
each pair. (b) The boxed region of (a) at true scale. In the circled pair
at $(-7,1)$ the two points are $1.3\times10^{-3}$ apart.}
\label{fig:multiset}
\end{figure}

\emph{The multiset.} For $t\in\R^2$ write $t=n+w$ with $n\in\Z^2$ and
$w\in D_\Lambda$. Then $Mt\in\Sigma$ iff the point $\sigma:=(At,t)\bmod\Z^4$ of
$\T^4$ lies on $\Sigma$, and in that case $w=w(\sigma)$ and
$p^\prime(\sigma)=At-Aw=An$. By Lemma~\ref{pprime},
\[
 \Lambda_\alpha=\bigl\{\,n+w(\sigma):\ n\in\Z^2,\ \sigma\in
 p^{\prime\,-1}(An\bmod\Z^2)\bigr\},
\]
so each lattice point $n$ carries exactly two points of $\alpha$, counted
with multiplicity, displaced from $n$ by less than $0.06$. They coincide
exactly when $An\equiv x_\pm\pmod{\Z^2}$, which never happens: the first
coordinate $(\sqrt2-1)n_1+(\sqrt3-1)n_2$ of $An$ is irrational unless $n=0$,
and $A0=0\neq x_\pm$. The two points of $p^{\prime\,-1}(x^\prime)$
are the solutions $x$ of the fixed point equation $x=x^\prime+A\,W(x)$, and
the map on the right is a contraction with constant $\|A\|L<0.16$. We
computed them by iteration, to machine precision. Figure~\ref{fig:multiset}
shows the $882$ points of $\alpha$ carried by the $441$ lattice points
$n\in[-10,10]^2$. The separation of the
two points at $n$ is $2|h(x)|$ to first order, and it is smallest
($\approx1.3\times10^{-3}$) at $n=(-7,1)$, where $An$ is close to a branch
point. As $n$ ranges over $\Z^2$, the points $An\bmod\Z^2$ are dense, so
pairs at arbitrarily small distance occur. This is why $\alpha$ is not
uniformly discrete.

\begin{figure}[ht]
\centering
\includegraphics[width=0.8\textwidth]{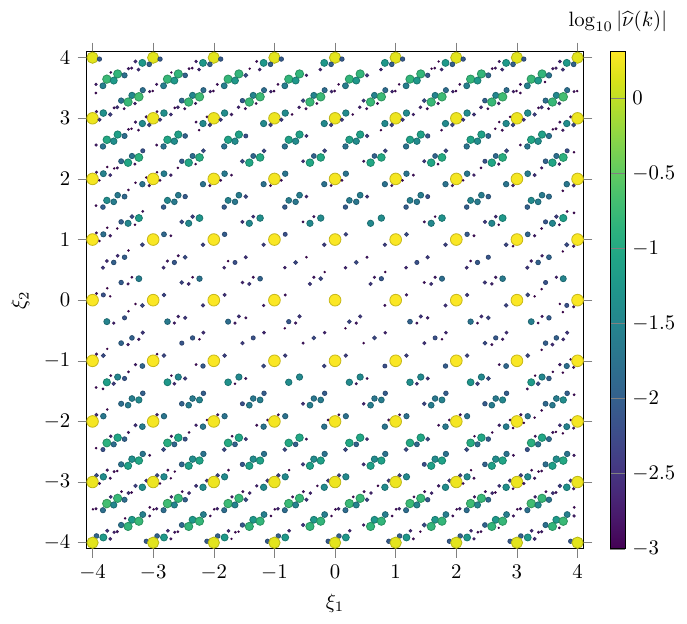}
\caption{The frequencies $\gamma(k)=M^{\mathsf T}k\in[-4,4]^2$ at which the
Fourier coefficient of $\mu_\alpha$ satisfies $|\widehat\nu(k)|>10^{-3}$,
for the matrix $A$ of Section~\ref{subsec:numerics}. The marker size and
colour indicate $\log_{10}|\widehat\nu(k)|$. Only finitely many frequencies
in this square have coefficients above any positive threshold, as
\eqref{locsum} requires, although $M^{\mathsf T}\Z^4$ is dense.}
\label{fig:spectrum}
\end{figure}

\emph{The Fourier transform.} We evaluated \eqref{nuhatbase} by the
midpoint rule on a $512\times512$ grid in $\T^2$, for all $k$ with
$|k_x|_\infty\le12$ and $\gamma(k)\in[-4,4]^2$: $40017$ coefficients in all.
The results reproduce $\widehat\nu(0)=2$ and the closed form
\eqref{nuhatky0}, $|\widehat\nu(\pm1,\pm1,0,0)|=2.281\times10^{-4}$, to
within $10^{-15}$. They agree with the results on a $256\times256$
grid to within $7\times10^{-9}$. The largest coefficient with
$|k_x|_\infty\ge10$ is $3.5\times10^{-5}$, so the truncation in $k_x$ does
not affect Figure~\ref{fig:spectrum}. That figure shows the $1211$
frequencies $\gamma(k)\in[-4,4]^2$ with $|\widehat\nu(k)|>10^{-3}$. The
dominant coefficients, close to $2$, sit at the integer points
$\gamma(0,k_y)=k_y$. This reflects the fact that $\alpha$ is a small
perturbation of $2\cdot\mathbf 1_{\Z^2}$. The remaining coefficients
lie along lines through these points in the directions of the columns of
$A^{\mathsf T}$. They grow with $|\gamma|$, in accordance with the factor
$(1+|\gamma(k)|)^3$ in Proposition~\ref{nudecay}: for $k_x$ fixed, the
oscillation of $\cos(2\pi k_y\cdot W)$ in \eqref{nuhatbase} grows with
$|k_y|$.

\begin{remark}
\begin{enumerate}
\item By Theorem \ref{FTmu}, $\mu_\alpha$ is a positive, translation bounded
measure whose Fourier transform is a pure point measure, but the set of atoms of
$\widehat{\mu_\alpha}$ is contained in, and by Proposition~\ref{generate}
generates, the dense group $M^{\mathsf T}\Z^4$. Moreover $\alpha$ is not
uniformly discrete (Remark 3 of Section~\ref{subsec:genus2}), and $\mu_\alpha$ is not
crystalline (Theorem~\ref{notcrystalline}). Measures whose Fourier transform is a
measure, and their relation to almost periodic sets, are studied in
\cite{lawton2} and \cite{favorov3}.
\item The bound \eqref{locsum} grows polynomially in $|\xi|$ because the
constant $K$ in Lemma~\ref{decay} grows like $(1+|\gamma|)^3$. We do not
know whether $\widehat{\mu_\alpha}$ is translation bounded, that is,
whether \eqref{locsum} holds with a constant independent of $\xi$.
\item The construction is a toral analogue of the cut and project scheme:
the coefficients of $\widehat{\mu_\alpha}$ are the Fourier coefficients of
the transverse measure $\nu$ on the window $\Sigma\cong\mathcal W$, and
\eqref{poisson} is the corresponding Poisson summation formula; compare
\cite{lagarias}.
\end{enumerate}
\end{remark}

\noindent {\bf Acknowledgements.} The author thanks Sergey Favorov for discussions about multisets. The author used Claude (Anthropic) to correct the manuscript and to draft the proofs of Lemma~\ref{Scont}, Lemma~\ref{nonlinear} and Theorem~\ref{notcrystalline}, the decomposability argument in Section~\ref{subsec:motivation}, the argument in Remark 1 of Section~\ref{subsec:genus2}, the proof in Section~\ref{subsec:numerics} that the rows of $M$ are linearly independent over $\Q$, Figures~\ref{fig:genus2T4}--\ref{fig:spectrum},
and the code for Section~\ref{subsec:numerics}. The author has verified these arguments and takes full responsibility for the content of the paper.


\begin{thebibliography}{99}

\bibitem{alon} L. Alon and M. Kummer,
{\it A characterization of uniformly discrete crystalline measures with unit weights.}
Preprint (2026), arXiv:2611.24286.

\bibitem{bourbaki} N. Bourbaki, {\it Topologie
G\'{e}n\'{e}rale. Chapitres 5 à  10.} Springer, Berlin, 2007.

\bibitem{corduneanu} C. Corduneanu,
{\it Almost Periodic Functions, 2nd edition.} Chelsea, New York, 1989.

\bibitem{farkas} H. M. Farkas and I. Kra, {\it Riemann Surfaces, 2nd edition.}
Graduate Texts in Mathematics 71, Springer, New York, 1992.

\bibitem{favorov1} S. Favorov and Y. Kolbasina,
{\it Almost periodic discrete sets.} Journal of Mathematical Physics,
Analysis, Geometry 6 (1) (2010) 34--47.
\url{https://mathnet.ru/eng/jmag140},
arXiv:1002.0091v1.

\bibitem{favorov3} S. Yu. Favorov, {\it Generalized Fourier quasicrystals,
almost periodic sets, and zeros of Dirichlet series.} Journal of Mathematical
Physics, Analysis, Geometry 20 (3) (2024) 279--297.
\url{https://doi.org/10.15407/mag20.03.02},
arXiv:2311.02728.

\bibitem{karube} T. Karube, {\it On the local cross-sections in locally
compact groups.} J. Math. Soc. Japan 10 (4) (1958) 343--347.

\bibitem{kolbasina}  Y. Kolbasina,
{\it On the property of discrete set in $\R^k$.}
Visn. Kharkiv. Univ.,
Ser. Mat. Prykl. Mat. Mekh. 826 (2008) 52--66. (Russian)

\bibitem{lagarias} J. C. Lagarias, {\it Mathematical quasicrystals and the problem of diffraction.}
In: Directions in Mathematical Quasicrystals, CRM Monograph Series 13, AMS, Providence, 2000, 61--93.

\bibitem{lawton1} W. M. Lawton, {\it Bohr almost periodic sets of toral type.} The Journal of Geometric Analysis 32, 60 (2022).
\url{https://doi.org/10.1007/s12220-021-00807-w},
arXiv:2107.10611.

\bibitem{lawton2} W. M. Lawton and A. K. Tsikh,
{\it Fourier quasicrystals on $\mathbb R^n.$}
The Journal of Geometric Analysis 35, 93
(2025). \url{https://doi.org/10.1007/s12220-025-01911-x}

\bibitem{luisto} R. Luisto and P. Pankka, {\it Sto\"ilow's theorem revisited.}
Expositiones Mathematicae 38 (3) (2020) 303--318.
\url{https://doi.org/10.1016/j.exmath.2019.04.002},
arXiv:1701.05726.

\bibitem{mostert} P. S. Mostert, {\it Local cross sections in locally
compact groups.} Proc. Amer. Math. Soc. 4 (1953) 645--649.

\bibitem{munkres} J. R. Munkres, {\it Topology. Second Edition.} Prentice-Hall, New Jersey, 2000.

\bibitem{pontryagin} L. Pontryagin,
{\it The theory of topological commutative groups.} Annals of Mathematics 35 (2) (1934) 361--388.
\url{https://doi.org/10.2307/1968438}

\bibitem{rudin} W. Rudin, {\it Fourier Analysis on Groups.} John Wiley, New York, 1962.

\bibitem{stoilow} S. Sto\"ilow, {\it Sur les transformations continues et la
topologie des fonctions analytiques.} Annales scientifiques de
l'\'Ecole Normale Sup\'erieure (3) 45 (1928) 347--382.

\bibitem{vankampen} E. van Kampen,
{\it Locally bicompact abelian groups and their character groups.} Annals of Mathematics 36
(2) (1935) 448--463.
\url{https://doi.org/10.2307/1968582}

\end{thebibliography}
\end{document}